\documentclass[11pt,reqno]{amsart}
\usepackage[T1]{fontenc}
\usepackage{lmodern,amsmath,amssymb,mathtools,microtype}
\DeclareMicrotypeSet[expansion]{bodytext}{
  encoding = T1, family = {rm*,sf*}, series = md*,
  size = {normalsize,footnotesize,small,large}
}
\UseMicrotypeSet[expansion]{bodytext}
\usepackage[letterpaper,textwidth=6.15in,textheight=9in,centering]{geometry}
\usepackage{xcolor}
\definecolor{ink}{RGB}{21,70,100}
\usepackage[colorlinks=true,allcolors=ink,pdfauthor={Ye Luo},pdftitle={Determinantal and Pfaffian representations of p-adic eigenvalue correlations}]{hyperref}
\usepackage[capitalize,noabbrev]{cleveref}
\newtheorem{theorem}{Theorem}[section]
\newtheorem{lemma}[theorem]{Lemma}
\newtheorem{corollary}[theorem]{Corollary}
\newtheorem{proposition}[theorem]{Proposition}
\theoremstyle{definition}
\newtheorem{definition}[theorem]{Definition}
\newtheorem{remark}[theorem]{Remark}
\numberwithin{equation}{section}
\newcommand{\C}{\mathbb C}
\newcommand{\Z}{\mathbb Z}
\newcommand{\Q}{\mathbb Q}
\newcommand{\PP}{\mathbb P}
\newcommand{\E}{\mathbb E}
\newcommand{\calO}{\mathcal O}
\newcommand{\rk}{\operatorname{rank}}
\newcommand{\Pf}{\operatorname{Pf}}
\newcommand{\diag}{\operatorname{diag}}
\newcommand{\arx}[1]{\href{https://arxiv.org/abs/#1}{\texttt{arXiv:#1}}}
\title[Determinantal and Pfaffian eigenvalue correlations]{Determinantal and Pfaffian representations of $p$-adic eigenvalue correlations}
\author{Ye Luo}
\date{}
\thanks{\textsc{School of Informatics, Xiamen University, Xiamen, Fujian 361005, China}}
\thanks{\textit{E-mail address}\enspace\href{mailto:luoye@xmu.edu.cn}{\texttt{luoye@xmu.edu.cn}}}

\begin{document}
\begin{abstract}
We determine when the correlations of the $\Q_p$-valued eigenvalues of
an $n\times n$ matrix with independent additive Haar entries in $\Z_p$
admit a determinantal or Pfaffian representation. On every nonempty
open ball in $\Z_p$, a single complex scalar kernel represents all
correlation orders if and only if $n=1$, while a single complex
$2\times 2$ block Pfaffian kernel does so if and only if $n\le 2$.
Neither representation exists for the limiting correlations as
$n\to\infty$. We allow nonsymmetric scalar kernels and impose no
positivity, continuity, or operator bounds. For $n\ge 4$ and
in the limit, a geometric condition on the singularities of
six-variable multilinear forms yields an eight-point obstruction
uniform in $n$. When $n=3$, both types of kernel exist through order
two and fail at order three. For the explicit densities in size three,
we also determine the smallest obstructing sample when the matrix
may depend on the sample and all subsets are tested. Every four-site
sample admits a block Pfaffian realization, whereas every open ball
contains five disjoint subballs such that no choice of one point
from each admits a realization. The classification extends to
canonical log gases over non-Archimedean local fields for every
$\beta>0$. The sharp five-site threshold also holds for three
particles at $\beta=1$. Under a nonconcentration hypothesis, the
limiting obstructions extend to matrices with independent entries.
\end{abstract}
\maketitle

\section{Introduction}
The real eigenvalues of a real Ginibre matrix repel one another
linearly at short distances, and their correlation functions are given
by Pfaffians of a single $2\times 2$ matrix kernel \cite{BS,Odd}. For
an $n\times n$ additive Haar random matrix over $\Z_p$, a Vandermonde
factor produces the same linear repulsion among nearby eigenvalues in
$\Q_p$ \cite{SVP}. Despite this resemblance, we show that a single
block Pfaffian kernel represents all base-field eigenvalue correlations
only when $n\le 2$. For $n\ge 3$, the obstruction already appears on
arbitrarily small open balls and persists in the large-matrix limit:
as several eigenvalues coalesce, their joint correlations violate
algebraic constraints that pair repulsion alone cannot detect.

Shen and Van Peski \cite[\S1.5]{SVP} ask whether determinantal
or Pfaffian structures arise in $p$-adic random matrix theory.
We answer this question for common correlation kernels of the
base-field eigenvalues. Eigenvalues outside the base field and
nontrivial Galois orbits involve different correlations
\cite{SVP,Ext}. For the arithmetic motivation, see \cite{KSV}.

\subsection{Kernels and the classification}
Fix a prime $p$, and let $A_n$ be an $n\times n$ random matrix whose
entries are independent with common law $\mu$, the additive Haar
probability measure on $\Z_p$. Let $\Xi_n$ denote the set of roots in
$\Q_p$ of the characteristic polynomial of $A_n$. By integrality all
such roots lie in $\Z_p$, and they are almost surely simple because the
discriminant is a nonzero polynomial in the matrix entries, whose zero
locus is null by induction and Fubini's theorem.

We work with ordered factorial moment densities: for every nonnegative
measurable function $g$ on $\Z_p^j$,
\[
 \E\sum_{(x_1,\ldots,x_j)\in\Xi_{n,\ne}^{j}}g(x_1,\ldots,x_j)
 =\int_{\Z_p^j}g(\boldsymbol x)\rho_j^{(n)}(\boldsymbol x)\,
                  d\mu^j(\boldsymbol x),
\]
where $\Xi_{n,\ne}^{j}$ is the set of ordered $j$-tuples of distinct
points of $\Xi_n$. In particular, $\rho_j^{(n)}=0$ whenever $j>n$. We
write $\rho_j^{(\infty)}$ for the limiting densities established in
\cite[Theorems 6.1 and 6.2]{SVP}; our results for $n=\infty$ apply to
these densities directly. When restricting attention to an open ball
$B\subseteq\Z_p$, we keep the eigenvalues falling in $B$ without
conditioning on the remaining eigenvalues or renormalizing $\mu$.

\begin{definition}\label{def:kernel}
A \emph{scalar determinantal representation through order $m$} on
$B$ consists of a function $K:B^2\to\C$ such that, for each
$1\le j\le m$ and $\mu^j$-almost every tuple in $B^j$,
\[
 \rho_j(x_1,\ldots,x_j)=\det[K(x_a,x_b)]_{a,b=1}^j .
\]
A \emph{block Pfaffian representation through order $m$} consists of a
function $L:B^2\to M_2(\C)$ satisfying $L(y,x)=-L(x,y)^{\mathsf T}$
and, under the same quantifiers,
\[
 \rho_j(x_1,\ldots,x_j)=\Pf[L(x_a,x_b)]_{a,b=1}^j ,
\]
where the two indices attached to each point are consecutive,
$J=\left(\begin{smallmatrix}0&1\\-1&0\end{smallmatrix}\right)$, and
$\Pf J=1$. The same kernel, including its diagonal values, must
represent the densities at every tested order; an unqualified
representation is one that holds at all orders. We impose no
continuity, positivity, self-adjointness, or operator bounds on the
kernel.
\end{definition}

\begin{theorem}[Classification]\label{thm:main}
For every prime $p$ and every nonempty open ball $B\subseteq\Z_p$,
the correlations $\rho_j^{(n)}$ admit a scalar determinantal
representation on $B$ if and only if $n=1$, and a block Pfaffian
representation if and only if $n\le 2$. Neither representation exists
in the limit $n=\infty$. The table below records sufficient orders for
nonexistence; when $n=3$, both types of representation exist through
order two.
\begin{center}
\begin{tabular}{lcc}
\hline
Matrix size & Scalar determinant & Block Pfaffian\\
\hline
$1$ & all orders & all orders\\
$2$ & fails by order 4 & all orders\\
$3$ & fails at order 3 & fails at order 3\\
$4\le n<\infty$ & fails by order 4 & fails by order 8\\
Limiting densities & fails by order 4 & fails by order 8\\
\hline
\end{tabular}
\end{center}
\end{theorem}

The proof concludes in \cref{sec:classification}. The hierarchy includes
the zero densities above the matrix size. We claim optimality of the
obstructing order only for $n=3$.

Every scalar kernel embeds into a block Pfaffian kernel via the
$2\times 2$ blocks
$\left(\begin{smallmatrix}0&K(x,y)\\-K(y,x)&0\end{smallmatrix}\right)$.
Reordering the indices so that all first indices of the $j$ pairs
precede all second indices introduces the sign $(-1)^{\binom j2}$,
which cancels the matching sign in the Pfaffian of the resulting
off-diagonal block matrix. Consequently, every block Pfaffian
obstruction automatically rules out scalar kernels as well, whereas the
separate scalar argument additionally handles $n=2$ and uses fewer
orders when $n\ge 4$. The exclusions in \cref{thm:main} concern
common kernels for the joint correlations on $B$. They place no
restriction on Fredholm formulas for individual observables.

\subsection{Optimal sample size when \texorpdfstring{$n=3$}{n=3}}
Call the distinct points $x_1,\ldots,x_m$ of a finite sample its
\emph{sites}, and write $[m]=\{1,\ldots,m\}$. For a subset
$S\subseteq[m]$ and a complex $2m\times 2m$ skew-symmetric matrix $A$,
let $A[S]$ denote the principal submatrix retaining the two indices of
each site in $S$ in their original order. A \emph{block realization} of
prescribed data $(p_S)$ is a skew-symmetric matrix $A$ satisfying
$\Pf A[S]=p_S$ for every tested subset, with $\Pf A[\varnothing]=1$.
For correlation data we take $p_S=\rho_{|S|}((x_i)_{i\in S})$ whenever
$S\ne\varnothing$, and we now allow $A$ to depend on the entire sample.

\begin{theorem}[Optimal sample size]\label{thm:five}
For $n=3$, take the pointwise versions in \eqref{eq:exactthree},
together with $\rho_1=1$ and $\rho_j=0$ for $j\ge 4$, and test all
subsets. Then every four-site sample in $\Z_p$ admits a block
realization, whereas every nonempty open ball in $\Z_p$ contains five
disjoint subballs such that no choice of one point from each admits a
block realization.
\end{theorem}

We prove the four-site assertion in \cref{sec:four} and complete the
proof after \cref{cor:powerfive}. Both assertions use the specified
versions of the densities. For any other versions, Fubini's theorem preserves
realizability for almost every quadruple and nonrealizability for
almost every tuple in the same product of five subballs.

The obstructing order in \cref{thm:main} and the minimal sample size in
\cref{thm:five} measure different notions of realizability. A common
kernel through order three must assign compatible blocks across
overlapping samples of arbitrary size, whereas \cref{thm:five} permits
the matrix to vary freely with the sample while enforcing exact
vanishing of the fourth- and fifth-order Pfaffians. The five-site argument concerns exact realization. For
$n\ge 4$ we also obtain stability under perturbations on eight sites.
On a suitable product of subballs, almost every correlation array
stays a positive distance from all block Pfaffian arrays, uniformly
in $n\ge 4$ including the limit (\cref{cor:gap}).

\subsection{Related work}
Non-Archimedean local fields do support stationary determinantal point
processes, such as those whose kernels are Fourier transforms of
indicator functions \cite{Qiu}. In our setting, the obstruction arises
instead from the relative rates at which the correlation densities
vanish as several points coalesce. For other structural aspects of
Pfaffian point processes, see Kargin's quaternion determinant criteria
\cite{Kargin}, Matsumoto's shifted Schur measure \cite{Matsu}, and the
conditional and Palm kernels of Bufetov, Cunden, and Qiu \cite{BCQ}.
Here we allow arbitrary complex blocks subject only to the skew-symmetry
rule in \cref{def:kernel}.

From an algebraic viewpoint, Borodin and Rains \cite[\S4]{BR}
investigated the projective varieties of determinantal and Pfaffian
correlation data; their Theorem~4.4 locates the first algebraic
constraints at four sites in the scalar setting and five sites in the
block Pfaffian setting. Specifically, the closure $P_4$ of four-site
Pfaffian data fills $\PP^{15}$, while the five-site closure $P_5$ is a
hypersurface in $\PP^{31}$. These dimension counts alone do not
decide whether the data in \eqref{eq:exactthree} admit exact block
realizations. In \cref{sec:five,sec:r6,sec:r8} we construct a
realization for every quadruple and exhibit a family of five-site
samples for which no realization exists. The argument uses the exact
fourth- and fifth-order zeros and requires no equation for $P_5$.

In the scalar case, Lin and Sturmfels \cite{LS} described the
four-site principal-minor ideal, and Gavrilova and Petrov
\cite[\S4]{GP} applied a test of Nanson to Grothendieck measures while
also discussing Pfaffian criteria. Our scalar proof avoids evaluating
the generators of the principal-minor ideal altogether by passing to a
rescaled limit of Schur complements.

\subsection{Overview of the proofs}
The scalar obstruction in \cref{sec:scalar} comes from a rank
contradiction as four sites coalesce. It applies for every $n\ge2$
and to the limiting densities. For $n\ge4$ and in the limit, the
block Pfaffian test in \cref{sec:test,sec:special} uses the geometry
of multilinear forms
with two singular points, in the spirit of the node loci of Weyman and
Zelevinsky \cite{WZ} and the four-site \emph{determinantal} criterion
of Borodin and Rains \cite[Theorem 4.6]{BR}. We first show that every
six-site block Pfaffian form lies in the Zariski closure $\mathcal D$
of forms possessing at least two distinct singular points
(\cref{thm:six}). Next, writing $e_j$ for the elementary symmetric
polynomial of degree $j$, we prove that for every $\lambda\ne 0$ the
eight-variable polynomial $e_4+\lambda e_3$ admits a specialization of
two variables whose residual six-variable form has a unique singular
point, which is an ordinary double point, and therefore lies outside
$\mathcal D$. A one-parameter eight-site collision isolates these two
degrees, and a polynomial specialization removes the dependence on the
residue field cardinality. Both steps take place in coefficient space and require
no bound on individual kernel entries.

When $n=3$, the fourth density vanishes, so the eight-site collision
loses its quartic term. In \cref{sec:third}, six exterior sites impose
linear constraints on the block joining two interior sites. A subball
with minimal Zariski closure of its image lets us impose constraints
from six interior distance shells on the same coefficient matrices,
giving a contradiction through order three.

\cref{sec:five,sec:r6,sec:r8} establish the sharp five-site
threshold in \cref{thm:five}. On four sites, constructing a realization
reduces to prescribing a Gram matrix and an oriented volume in the
space of $2\times 2$ traceless matrices. On five sites, nonzero
triple Pfaffians and a zero full Pfaffian leave ranks six and eight.
The fourth-order zeros further constrain the rank-eight case.
In rank six, normalizing the site frames reduces
the problem to a limiting matrix whose vanishing minors force two
triples of points in an affine plane to be collinear, contradicting the
triple coefficients. In rank eight, the linear relations among the five
site planes produce a projective plane inside the associated cubic
hypersurface; exploiting the symmetry between two sites converts this
plane into a rank condition along one of fifteen secants of a conic,
all of which are ruled out simultaneously by an irreducibility argument
and a projective rescaling of a single moving secant.

\cref{sec:end} gives two applications. For canonical log gases over
any non-Archimedean local field, the classification and the sharp
order-three obstruction at $N=3$ hold for every $\beta>0$. At $\beta=1$
the three-particle gas also has the sharp five-site threshold. Thus
over $\Z_p$ the threshold survives conditioning on complete splitting. Finally, Shen's
expectation universality theorem \cite{Shen} extends the limiting
obstructions to independent non-Haar entries under explicit
nonconcentration assumptions.

\section{The collision law}\label{sec:law}
Our four- and eight-site tests use only the leading asymptotics of
the densities as the sites coalesce. For Haar matrices we verify these
asymptotics uniformly in the matrix size and derive the exact densities
for $n=3$ used in \cref{sec:third,sec:five}.

Fix a non-Archimedean local field with ring of integers $\calO$,
uniformizer $\pi$, and residue field cardinality $q$. Normalize the
absolute value by $|\pi|=q^{-1}$ and let $\mu$ be the additive Haar
probability measure on $\calO$; all kernel identities below are taken
with respect to $\mu$, even when the observation is restricted to a
smaller ball. For distinct points $x_1,\ldots,x_j\in\calO$, set
\[
 V_j(\boldsymbol x)=\prod_{1\le a<b\le j}|x_a-x_b|,
 \qquad D(\boldsymbol x)=\max_{a,b}|x_a-x_b|.
\]
Set $V_1=1$, $D(x_1)=0$, and assume $\rho_1=c_1$ is constant.
For $j\ge 2$ suppose the densities admit versions satisfying
\begin{equation}\label{eq:profile}
 \rho_j(\boldsymbol x)=V_j(\boldsymbol x)^\beta
             \bigl(c_j+o(1)\bigr)\qquad\text{as }D(\boldsymbol x)\to0,
\end{equation}
uniformly off the diagonals with a common $\beta>0$. If $\rho_j\equiv0$, take $c_j=0$.

\begin{theorem}\label{thm:general}
Let $B\subseteq\calO$ be a nonempty open ball.
\begin{enumerate}
\item If \eqref{eq:profile} holds through order four with $c_1,c_2>0$,
then no scalar determinantal representation through order four exists
on $B$.
\item If \eqref{eq:profile} holds through order eight with $c_3c_4\ne0$,
then no block Pfaffian representation through order eight exists on $B$.
\end{enumerate}
\end{theorem}

We prove part~(1) in \cref{sec:scalar}. For part~(2), we establish a
necessary condition for six-site Pfaffian data in \cref{sec:test}
and violate it by an eight-site collision in \cref{sec:special}.

\begin{proposition}\label{prop:profile}
For the $\Q_p$-valued eigenvalues of $A_n$ and for the limiting
densities, \eqref{eq:profile} holds with $\beta=1$. More precisely,
for every $1\le j\le n$ (with $n$ finite or infinite),
\begin{equation}\label{eq:density}
 \rho_j^{(n)}(\boldsymbol x)=V_j(\boldsymbol x)
 \left(\frac{\prod_{i=1}^j(1-p^{-i})}{(1-p^{-1})^j}
              +O_{p,j}(D(\boldsymbol x))\right),
\end{equation}
where for fixed $p$ and $j$ the implied constant is uniform over all
$n\ge j$, including $n=\infty$.
\end{proposition}

\begin{proof}
When all field extensions are taken to be $\Q_p$, the distinct
non-conjugate tuples of \cite[Definition 1.4 and (1.10)]{SVP} are
precisely the ordered $j$-tuples of distinct rational roots. Because
all lattices in $\Q_p$ lie in a single orbit under powers of $p$, the
lattice factor of \cite[Definition 1.6]{SVP} equals $(1-p^{-1})^{-1}$.
For finite $n$, \cite[Lemma 1.13, (1.24)]{SVP} therefore gives
\begin{equation}\label{eq:svp}
 \frac{\rho_j^{(n)}(\boldsymbol x)}{V_j(\boldsymbol x)}
 =\frac{\prod_{i=n-j+1}^n(1-p^{-i})}{(1-p^{-1})^j}
    \E\prod_{a=1}^j|\det(H-x_a I)|_p ,
\end{equation}
where $H$ is an $(n-j)\times(n-j)$ additive Haar matrix over $\Z_p$ and
the empty determinant is $1$. Here the matrix polynomial in
\cite[(1.24)]{SVP} is $\prod_{a=1}^j(H-x_a I)$, whose determinant
factors by multiplicativity, and no factorial appears because we use
ordered tuples.

By translation invariance of $H$, we may replace $H$ by $H+x_1 I$. Each
resulting determinant $\det(H-(x_a-x_1)I)$ differs from $\det H$ by an
element of $(x_a-x_1)\Z_p$, so its $p$-adic absolute value differs from
$|\det H|_p$ by at most $D(\boldsymbol x)$. Since all $j$ factors lie
in $[0,1]$ and the $a=1$ factor is unchanged, replacing the product by
$|\det H|_p^j$ alters the expectation by at most $(j-1)D(\boldsymbol x)$.

We next evaluate the $j$th determinant moment of a $d\times d$ Haar
matrix $H_d$:
\begin{equation}\label{eq:moment}
 \E|\det H_d|_p^j=\prod_{i=1}^d\frac{1-p^{-i}}{1-p^{-i-j}} .
\end{equation}
For $d=0$ both sides are one. For $d\ge1$, let $M$ be the
minimum $p$-adic valuation among the entries
of the first column of $H_d$, so that $\Pr(M\ge k)=p^{-dk}$ for every
$k\ge 0$. Conditional on the first column, unimodular row operations
using the first entry of minimal valuation as pivot depend measurably on
that column, send it to $p^M e_1$ almost surely, and preserve the joint
Haar law of the remaining columns. Expanding along the first column
therefore leaves a $(d-1)\times(d-1)$ Haar matrix independent of $M$.
Since $\Pr(M=k)=(1-p^{-d})p^{-dk}$, the first column contributes the
factor
\[
 \E p^{-jM}=(1-p^{-d})\sum_{k\ge0}p^{-(d+j)k}
            =\frac{1-p^{-d}}{1-p^{-d-j}},
\]
and iterating down to the empty matrix proves \eqref{eq:moment} (see
also Evans \cite{Evans}).

To observe that the leading coefficient in \eqref{eq:density} does not
depend on $n$, set $b_m=\prod_{i=1}^m(1-p^{-i})$ with $b_0=1$. For
$d=n-j$, the prefactor in \eqref{eq:svp} and the moment
\eqref{eq:moment} combine as
\[
 \frac{b_n}{b_{n-j}(1-p^{-1})^j}
 \,\frac{b_{n-j}b_j}{b_n}
 =\frac{b_j}{(1-p^{-1})^j}.
\]
Because the prefactor in \eqref{eq:svp} is bounded above by
$(1-p^{-1})^{-j}$, the error in the quotient is at most
$(j-1)(1-p^{-1})^{-j}D(\boldsymbol x)$ independently of $n$. Letting
$n\to\infty$ at fixed distinct points via \cite[Theorem 6.1]{SVP}
carries the same uniform estimate to the limiting densities.
\end{proof}

In particular, $c_1=1$ for all $n$. For $n\ge 2$, $c_2=1+p^{-1}$,
matching the leading contribution from the $k=\pm 1$ terms in the theta series of
\cite[Theorem 1.2]{SVP}.

\subsection{Exact correlations when \texorpdfstring{$n=3$}{n=3}}
For pairwise distinct points, write $a=p^{-1}$ and $r=|x-y|_p$.
Alongside $\rho_1^{(3)}=1$, the second and third densities take the
exact form
\begin{align}
 \rho_3^{(3)}(x,y,z)&=(1+a)(1+a+a^2)\,r|x-z|_p|y-z|_p,\notag\\
 \rho_2^{(3)}(x,y)&=(1+a)r-(a+a^3)r^4. \label{eq:exactthree}
\end{align}
The triple density follows immediately from \eqref{eq:svp}. To obtain
the pair density, observe that whenever a cubic characteristic
polynomial has two distinct roots in $\Q_p$, its remaining linear
factor provides a third root in $\Q_p$, which is almost surely distinct
from the first two since the discriminant is nonzero. Every ordered
pair of roots in $\Z_p$ therefore extends uniquely to an ordered triple
with the third root ranging over all of $\Z_p$, so integrating
$\rho_3^{(3)}(x,y,z)$ over $z\in\Z_p$ recovers $\rho_2^{(3)}(x,y)$
almost everywhere. Translating $x$ to $0$ and writing $\delta=y-x$, we
split the integral of $|z|_p|z-\delta|_p$ into two regions: the outer
shells $|z|_p>r$ contribute $(1-a)(1-r^3)/(1-a^3)$, while substituting
$z=\delta w$ on $|z|_p\le r$ contributes
\[
 r^3\int_{\Z_p}|w|_p|w-1|_p\,d\mu(w)
   =r^3\left(1-2a+\frac{2a^2}{1+a}\right),
\]
since the residue classes of $0$ and $1$ each contribute $a^2/(1+a)$
inside the parentheses and the remaining $p-2$ classes contribute
$1-2a$ in total (including when $p=2$). Summing both contributions and
multiplying by $(1+a)(1+a+a^2)r$ gives \eqref{eq:exactthree}, which we
adopt as pointwise versions. The same expression also follows directly
from \eqref{eq:svp} with a $1\times 1$ auxiliary matrix, whether or not
$x,y$ are restricted to a smaller observation ball.

\subsection{Simultaneous sampling}
Because a kernel identity is required only almost everywhere, we cannot
evaluate it at prescribed individual points. We can, however, prescribe
all pairwise distances among a finite sample while maintaining a single
realizing matrix across all tested subsets.

\begin{lemma}[Sampling]\label{lem:sample}
Let $B\subseteq\calO$ be a nonempty open ball with center $b$, and fix
distinct elements $z_1,\ldots,z_m\in\calO$ and an integer
$1\le \ell\le m$ with $m\ge 2$. For every sufficiently large $k$, there
exist disjoint subballs $B_1,\ldots,B_m\subseteq B$ such that every
tuple $(x_i)\in\prod_{i=1}^m B_i$ satisfies
\[
 |x_i-x_j|=q^{-k}|z_i-z_j|\qquad(i\ne j).
\]
Moreover, if a representation through order $\ell$ exists on $B$, then
almost every tuple in $\prod_{i=1}^m B_i$ satisfies the representation
identities simultaneously on all subsets of sizes $1$ through $\ell$.
\end{lemma}
\begin{proof}
Choose an integer $h$ with $q^{-h}<\min_{i\ne j}|z_i-z_j|$, and set
$B_i=b+\pi^k z_i+\pi^{k+h}\calO$. For $k$ sufficiently large, these
subballs are disjoint and contained in $B$, and the strong triangle
inequality enforces the displayed distances throughout their product.
Since $\prod_{i=1}^m B_i$ has positive measure, the inverse image of
the exceptional null set for each tested subset under coordinate
projection is null by Fubini's theorem. Taking the finite union over
all subsets of sizes $1$ through $\ell$ (absorbing the null sets
associated with the chosen density versions and skew-symmetry
identities) leaves a full-measure subset of $\prod_{i=1}^m B_i$.
\end{proof}

\section{The four-point scalar obstruction}\label{sec:scalar}

Eliminating one of four coalescing sites produces a $3\times 3$ Schur
complement. The three- and four-site minors force its rescaled limit
to have rank one, whereas the pair densities force the symmetric part
of that limit to have rank three.

\begin{proof}[Proof of \cref{thm:general}\textup{(1)}]
Suppose a scalar kernel $K$ represents the correlations through order
four on $B$. Dividing $K$ by $c_1$ and replacing $\rho_j$ by
$\rho_j/c_1^j$, we may assume $c_1=1$ and write $c=c_2/c_1^2>0$. Apply
\cref{lem:sample} to the four sites indexed by $0,1,2,3$ with
\[
 (z_0,z_1,z_2,z_3)=(0,1,\pi,1+\pi),\qquad
 d_{ij}=|z_i-z_j|^\beta,\qquad t=q^{-k\beta}.
\]
Here $d_{02}=d_{13}=q^{-\beta}$ and $d_{ij}=1$ for the other four
pairs, a configuration that remains valid even when $q=2$. Let $M$ be
the sampled kernel matrix and $P_I$ its principal minor on $I$, where
we suppress the dependence on $k$ and omit braces on index sets. By
\eqref{eq:profile},
\begin{equation}\label{eq:order}
 M_{ii}=1,\qquad P_{ij}=ctd_{ij}+o(t),\qquad
 P_{ij\ell}=O(t^3),\qquad \det M=O(t^6).
\end{equation}

\subsection{Controlling a nonsymmetric kernel}
For each $i\in\{1,2,3\}$, we have $M_{0i}M_{i0}=1-P_{0i}\to 1$. Once
$k$ is sufficiently large, replace $M$ by $D^{-1}MD$ with
$D=\diag(1,M_{01}^{-1},M_{02}^{-1},M_{03}^{-1})$. This sets
$M_{0i}=1$ for $i>0$ and preserves all principal minors. Write
$u_i=M_{i0}=1-P_{0i}$. The Schur complement $S$ of $M_{00}$ satisfies
\[
 S_{ij}=M_{ij}-u_i,\quad S_{ii}=P_{0i},\quad
 S_{ij}S_{ji}=S_{ii}S_{jj}-P_{0ij}\quad(i\ne j),\quad \det S=\det M.
\]
In particular, $S_{ij}S_{ji}=O(t^2)$. Expanding the $2\times 2$ minor
$P_{ij}$ likewise yields
\begin{equation}\label{eq:sum}
 u_jS_{ij}+u_iS_{ji}=1-P_{ij}-u_i u_j-S_{ij}S_{ji}=O(t).
\end{equation}
On its own, the product bound $S_{ij}S_{ji}=O(t^2)$ would allow
$S_{ij}$ and $S_{ji}$ to have different orders of magnitude. Setting
$a=u_jS_{ij}/t$ and $b=u_iS_{ji}/t$, however, we see that both $a+b$
and $ab$ remain bounded as $t\to 0$. Since $a$ and $b$ are the roots of
$X^2-(a+b)X+ab$, both quantities are bounded, and since $u_i,u_j\to 1$,
it follows that $S_{ij},S_{ji}=O(t)$ without any symmetry assumption on
$K$.

\subsection{A rank contradiction}
Passing to a subsequence along which $S/t\to T$, we read off from
\eqref{eq:order} and \eqref{eq:sum} that
\begin{align*}
 T_{ii}&=cd_{0i}, & T_{ij}T_{ji}&=T_{ii}T_{jj},\\
 T_{ij}+T_{ji}&=c(d_{0i}+d_{0j}-d_{ij}),&\det T&=0,
\end{align*}
where the product identity uses $P_{0ij}/t^2\to 0$ and $\det T=0$ uses
$\det S/t^3\to 0$. To deduce that $\rk T=1$, divide each row $i$ of $T$
by $T_{ii}\ne 0$ to form a matrix $R$ with $R_{ii}=1$ and
$R_{ij}R_{ji}=1$. Writing $w=R_{12}R_{23}R_{31}$, we compute
\[
 0=\det R=w+w^{-1}-2,
\]
so $(w-1)^2=0$ and hence $w=1$. Combined with $R_{ji}=R_{ij}^{-1}$,
this gives $R_{ij}=R_{i1}R_{1j}$ for all $i,j$, showing that $\rk T=1$
and therefore $\rk(T+T^{\mathsf T})\le 2$. Yet with $s=q^{-\beta}$,
\[
 T+T^{\mathsf T}=c
 \begin{pmatrix}2&s&2-s\\s&2s&s\\2-s&s&2\end{pmatrix},
 \qquad \det(T+T^{\mathsf T})=4c^3s^2(2-s)>0 .
\]
This contradiction proves part~(1). Beyond the first two orders we
used only $P_{0ij}=o(t^2)$ and $\det M=o(t^3)$.
\end{proof}

\section{A six-site test for block Pfaffians}\label{sec:test}

To obstruct a block Pfaffian kernel, we encode all block principal
Pfaffians of a sample as the coefficients of a multilinear form. On six
sites, this form obeys a projective-geometric constraint that persists
under both variable specialization and coefficientwise limits. We will
violate this constraint by exhibiting a form whose sole singular point
is an ordinary double point.

For an alternating form $\omega$ on a $2m$-dimensional complex vector
space, we take its Pfaffian in a chosen basis to be the coefficient of
the volume form in $\omega^m/m!$, so that
$\Pf(SAS^{\mathsf T})=\det(S)\Pf(A)$. The identities used below are
special cases of the Pfaffian minor calculus; see \cite{IW}.

Given a complex $2m\times 2m$ skew-symmetric matrix $A$ with paired
indices as in \cref{thm:five}, define its multilinear Pfaffian form by
\begin{equation}\label{eq:form}
 F_A(X,Y)=\sum_{S\subseteq[m]}\Pf A[S]\prod_{i\in S}Y_i
                                         \prod_{i\notin S}X_i ,
\end{equation}
where each pair $[X_i:Y_i]$ is a homogeneous coordinate on $\PP^1$ over
$\C$. On the chart $X_i=1$ we write $z_i=Y_i$, whereas on the opposite
chart $Y_i=1$ we have
\begin{equation}\label{eq:opp}
 F_A(x,\mathbf 1)=\Pf\bigl(A+\diag(x_1J,\ldots,x_mJ)\bigr),
\end{equation}
because selecting a diagonal block from $\diag(x_iJ)$ deletes two
consecutive indices with a positive sign.

A point of $(\PP^1)^m$ is \emph{singular} for a multilinear form of
multidegree $(1,\ldots,1)$ if the value and all first partial
derivatives vanish in a local affine chart; at such a point,
nonsingularity of the Hessian is independent of the choice of chart and
local trivialization. We call a singular point with nonsingular Hessian
an \emph{ordinary double point}.

\begin{lemma}\label{lem:closed}
In the affine coefficient space of multilinear forms on $(\PP^1)^6$,
let $\mathcal D$ denote the Zariski closure of the locus of forms
having at least two distinct singular points. Then any form possessing
exactly one singular point, which is an ordinary double point, lies
outside $\mathcal D$.
\end{lemma}
\begin{proof}
Let $I$ be the incidence of a form and two ordered distinct
singular points, and let $\pi$ be the projection from the product
of the coefficient space with $(\PP^1)^6\times(\PP^1)^6$ to the
coefficient space. By projectivity, $\pi(\overline I)$ is closed.
It contains $\pi(I)$ and therefore $\mathcal D$. Conversely,
$\pi^{-1}(\mathcal D)$ is closed and contains $I$, so it contains
$\overline I$. Thus $\pi(\overline I)=\mathcal D$.

Because singularity is defined in each affine chart by the vanishing of
the local polynomial $f$ and its gradient, every point in the closure
of the incidence still consists of a form together with two (possibly
coincident) singular points. Near a coincident pair, work in a single
affine chart covering both points. Taking divided differences one
coordinate at a time yields a matrix $H_f(u,v)$ whose entries depend
polynomially on the coefficients of $f$ and on $(u,v)$, and which
satisfies
\[
 \nabla f(u)-\nabla f(v)=H_f(u,v)(u-v),\qquad
 H_f(u,u)=\operatorname{Hess}f(u).
\]
At any pair of distinct singular points, $u-v\ne 0$ lies in the kernel
of $H_f(u,v)$, so $\det H_f(u,v)=0$. Since intersecting the closure
with an open chart gives the relative closure of the intersection, the
equation $\det H_f(u,v)=0$ persists across the closure in every affine
chart, including at points with coordinates at infinity, and forces
$\det\operatorname{Hess}f(u)=0$ whenever $u=v$. Thus every form in
$\mathcal D$ either has at least two distinct singular points or has a
singular point with singular Hessian.
\end{proof}

\begin{theorem}[Six-site condition]\label{thm:six}
For every $12\times 12$ complex skew-symmetric matrix $A$, the form
$F_A$ belongs to $\mathcal D$.
\end{theorem}

\begin{proof}
By \eqref{eq:opp}, any point where the pencil
$A+\diag(x_1J,\ldots,x_6J)$ has corank at least four is a singular point
of its Pfaffian. We will construct a single matrix $A_0$ whose pencil
admits two such points that persist under all small skew-symmetric
perturbations; Zariski closedness will then extend membership in
$\mathcal D$ to every $A$.

\smallskip
\noindent\emph{Choosing the two kernel subspaces.}
Let $\Omega=\diag(J,\ldots,J)$ consist of six copies of $J$, and let
$E_i$ be the alternating form equal to $J$ in block $i$ and zero
elsewhere, so that $\Omega=\sum_{i=1}^6 E_i$. We seek two mutually
$\Omega$-orthogonal symplectic four-planes $W,Z\subset\C^{12}$ such
that
\begin{equation}\label{eq:regular}
 E_1|_U,\ldots,E_6|_U\text{ form a basis of }\bigwedge\nolimits^2 U^*
 \qquad(U=W,Z).
\end{equation}
Since $\dim\bigwedge^2(\C^4)^*=6$ matches the number of blocks, we can
realize \eqref{eq:regular} on a single plane by embedding $\C^4$ into
$\C^{12}$ via the six stacked row pairs $(e_a^{\mathsf T},e_b^{\mathsf T})$
for $1\le a<b\le 4$. The pullbacks of the $E_i$ are then the six
coordinate wedges, and their sum has Pfaffian $1-1+1=1$, so the image
is symplectic.

Consider now the variety of ordered pairs $(W,Z)$ of mutually
$\Omega$-orthogonal symplectic four-planes. The first plane $W$ ranges
over the nonempty symplectic open subset of $\operatorname{Gr}(4,12)$,
over which $W^\perp$ forms a symplectic vector bundle of rank eight.
The relative Grassmannian of four-planes inside $W^\perp$ is locally a
product of an irreducible base with $\operatorname{Gr}(4,8)$, with any
two nonempty trivializing opens overlapping, and is therefore
irreducible. Requiring $Z\subset W^\perp$ to be symplectic cuts out an
open subset meeting every fiber (as one may take two hyperbolic pairs
from a symplectic basis of $W^\perp$), so the resulting pair variety is
irreducible as well.

By the determinant criterion, \eqref{eq:regular} defines an open
condition on $W$ that is nonempty by our explicit example and the
surjectivity of the first projection. Interchanging $W$ and $Z$ gives
the same conclusion for $Z$, so the two nonempty open subsets
intersect. Fix a pair $(W,Z)$ in their intersection.

\smallskip
\noindent\emph{Persistence of the two singular points.}
Set $T=(W\oplus Z)^{\perp_\Omega}$, and define $A_0$ on the orthogonal
decomposition $\C^{12}=W\oplus Z\oplus T$ with zero cross terms and
restrictions $0$, $-\Omega|_Z$, and $\Omega|_T$, respectively. Then
$A_0$ has kernel $W$, while $A_0+\Omega$ restricts to $\Omega|_W$ on
$W$ and $2\Omega|_T$ on $T$ and therefore has kernel $Z$. Hence the
pencil
\[
 A_0+\sum_{i=1}^6 x_i E_i
\]
has corank four at both $x=0$ and $x=\mathbf 1$. At each of these two
points, the Pfaffian and all of its first derivatives vanish, because
differentiating with respect to $x_i$ leaves the Pfaffian of the
remaining ten indices of a rank-eight matrix.

We now verify that both singular points persist under every
sufficiently small skew-symmetric perturbation of $A_0$. At either
solution, split off the kernel $U$ together with a fixed complement on
which the form is nondegenerate, so that locally the pencil takes the
block form
\[
 \begin{pmatrix}P&Q\\-Q^{\mathsf T}&R\end{pmatrix},\qquad
 R\text{ invertible}.
\]
Congruence by
$\left(\begin{smallmatrix}I&-QR^{-1}\\0&I\end{smallmatrix}\right)$
block-diagonalizes this matrix into $P+QR^{-1}Q^{\mathsf T}$ and $R$.
Because $R$ is invertible, corank four is equivalent to the six scalar
equations $P+QR^{-1}Q^{\mathsf T}=0$. At the base solution $P=Q=0$,
the quadratic term $QR^{-1}Q^{\mathsf T}$ has vanishing differential,
so the derivative of these six equations with respect to $x$ is simply
$(h_i)\mapsto\sum_{i=1}^6 h_i E_i|_U$, which is an isomorphism by
\eqref{eq:regular}. Applying the complex implicit function theorem in
disjoint neighborhoods of $x=0$ and $x=\mathbf 1$ yields two distinct
singular points for every skew-symmetric matrix $A$ sufficiently close
to $A_0$.

Thus the polynomial map $A\mapsto F_A$ sends a nonempty Euclidean open
set into $\mathcal D$. Its preimage of the Zariski-closed set
$\mathcal D$ must therefore be the entire space of $12\times 12$
skew-symmetric matrices, since a complex polynomial vanishing on a
nonempty Euclidean open set vanishes identically. At a special
matrix the two points may coalesce, which explains the closure
in the definition of $\mathcal D$.
\end{proof}

\begin{corollary}[Contraction]\label{cor:contract}
For any $m\ge 6$, fix the last $m-6$ coordinate pairs of $F_A$ at
arbitrary projective values. The resulting six-variable form lies in
$\mathcal D$ (including when it vanishes identically), and the same
remains true after multiplying by scalars, independently rescaling the
variables $Y_i$, or passing to coefficientwise limits.
\end{corollary}
\begin{proof}
When $m=6$, the claim follows directly from \cref{thm:six} together
with the invariances verified below. For $m>6$, consider first the
generic case in which the fixed coordinates satisfy $Y_i=1$ and the
trailing block $R=A[\{7,\ldots,m\}]+\diag(x_iJ)_{i>6}$ is invertible,
a nonempty open condition because $\prod_{i>6}x_i$ enters $\Pf(R)$ with
coefficient $1$. Applying the same unimodular triangular congruence as
in the proof of \cref{thm:six} on the chart \eqref{eq:opp} yields
\[
 \Pf\begin{pmatrix}P&Q\\-Q^{\mathsf T}&R\end{pmatrix}
 =\Pf(R)\Pf(P+QR^{-1}Q^{\mathsf T}),
\]
where only $P$ depends on the six free variables through the original
diagonal pencil. Homogenizing therefore produces a scalar multiple of a
six-site Pfaffian form, which belongs to $\mathcal D$ by
\cref{thm:six}. Since $\mathcal D$ is a closed cone invariant under
projective coordinate changes in each $\PP^1$ factor (as these preserve
distinct singular points), passing to closures extends membership in
$\mathcal D$ to arbitrary fixed projective values, zero rescalings,
and coefficientwise limits.
\end{proof}

\section{An eight-site collision}\label{sec:special}
The two extra sites in the eight-point test act as adjustable
parameters controlling the singularities of a six-variable form. When
eight sites coalesce, a suitable rescaling isolates the cubic and
quartic terms of the correlation polynomial. We first specialize the
last two variables of the symmetric polynomial $e_4+\lambda e_3$ so
that the resulting six-variable form has a unique singular point, an
ordinary double point, and then show that any hypothetical block
Pfaffian kernel would force this same form into $\mathcal D$,
contradicting \cref{lem:closed}.

Throughout this section, $e_j$ denotes the elementary symmetric
polynomial of degree $j$ (with $e_0=1$), and we identify multi-affine
polynomials with their separate homogenizations of multidegree
$(1,\ldots,1)$ via the chart $X_i=1$.

\begin{lemma}\label{lem:symmetric}
For every $\lambda\in\C^\times$, there is a specialization of the last
two variables of $e_4+\lambda e_3$ in eight variables for which the
resulting six-variable form has a unique singular point, and that point
is an ordinary double point.
\end{lemma}
\begin{proof}
We begin by constructing a generic symmetric form with the desired
singularity pattern. Consider
\[
 f(z)=\sum_{j=0}^4 b_j e_j(z_1,\ldots,z_6),
\]
where $b_4=1$ and $b_0,\ldots,b_3$ are algebraically independent over
$\Q$.

Examine a point of $(\PP^1)^6$ with exactly $r$ infinite coordinates
($X_i=0$), and denote by $z$ the tuple of the remaining $6-r$ finite
coordinates. When $0\le r\le 3$, restricting $f$ to this stratum yields
\[
 g(z)=\sum_{j=0}^{d}b_{r+j}e_j(z),\qquad d=4-r.
\]
At any singular point on this stratum, $g$ and all of its partial
derivatives along the stratum must vanish (no normal derivatives are
needed for $0\le r\le 3$). For each index $i$, the coefficient of
$b_{r+j}$ in $\partial_i g$ is the elementary symmetric polynomial
$e_{j-1}$ with $z_i$ omitted; dividing the generating function
$\prod_l(1+z_l u)$ by $1+z_i u$ shows that every distinct finite
coordinate value $z_i$ is a root of the univariate polynomial
\[
 H(T)=\sum_{j=1}^d b_{r+j}
       \sum_{b=0}^{j-1}(-T)^b e_{j-1-b}(z).
\]
Because $H$ has leading term $(-1)^{d-1}T^{d-1}$ (using $b_4=1$), the
number $s$ of distinct finite coordinates must satisfy $1\le s\le d-1$,
which already rules out $d=1$ ($r=3$).

For the remaining values $r\in\{0,1,2\}$, pick one derivative
$\partial_i g=0$ for each of the $s$ distinct coordinate values. Viewed
as linear equations in $b_{r+1},\ldots,b_{r+s}$, their coefficient
matrix evaluates polynomials of degrees $0,\ldots,s-1$ with leading
coefficients $\pm 1$ at $s$ distinct points and is therefore invertible
by Vandermonde. Solving this system determines $b_{r+1},\ldots,b_{r+s}$,
after which $g=0$ determines $b_r$. Once the integer multiplicities of
the $s$ distinct coordinate values are fixed, the elementary symmetric
functions of $z$ are polynomials in those $s$ values, so
$b_r,\ldots,b_3$ all lie in the field generated over $\Q$ by the $s$
values and the $d-s-1$ remaining free coefficients. That field has
transcendence degree at most $d-1$, contradicting the algebraic
independence of the $d$ coefficients $b_r,\ldots,b_3$ and ruling out
all strata with $0\le r\le 3$.

At $r=4$, the restricted form evaluates identically to $1$. At $r=5$,
differentiating with respect to the reciprocal coordinate of any
infinite factor gives $1$ from the monomial supported on the other four
infinite indices. Finally, at the single point $r=6$ where all
coordinates are infinite, the local polynomial in $w_i=X_i/Y_i$ begins
with $e_2(w)$, whose Hessian has diagonal entries $0$ and off-diagonal
entries $1$, hence eigenvalues $5,-1,-1,-1,-1,-1$. Thus $(\infty,\ldots,\infty)$
is the unique singular point of $f$ and is an ordinary double point.

To realize this singularity pattern by specializing $e_4+\lambda e_3$,
choose a root $v\in\C$ of the nonconstant quartic $f(v,\ldots,v)$.
Translating every coordinate by $v$ fixes infinity and acts by a
projective automorphism, producing a symmetric multi-affine polynomial
with zero constant term:
\[
 f(z+v\mathbf1)=e_4(z)+d_1 e_3(z)+d_2 e_2(z)+d_3 e_1(z).
\]
Here $d_3\ne 0$, for otherwise the origin would be a second singular
point. Factor $T^3+d_1T^2+d_2T+d_3=(T+a)(T+b)(T+c)$ over $\C$; since
$d_1,d_2,d_3$ are the elementary symmetric functions of $a,b,c$ and
$d_3=abc\ne 0$, all three parameters are nonzero and
\[
 f(z+v\mathbf 1)=e_4(z,a,b)+c\, e_3(z,a,b).
\]
Setting $u=\lambda/c\in\C^\times$, we obtain
\[
 e_4(uz,ua,ub)+\lambda e_3(uz,ua,ub)=u^4 f(z+v\mathbf 1).
\]
Because rescaling the six free variables preserves the singularity
pattern, specializing the last two variables to $(ua,ub)$ produces a
six-variable form with a unique ordinary double point.
\end{proof}

\begin{proof}[Proof of \cref{thm:general}\textup{(2)}]
Suppose a single block Pfaffian kernel represents the correlations
through order eight on $B$. Fix any eight distinct elements
$u_1,\ldots,u_8\in\calO$. For each sufficiently large $k$,
\cref{lem:sample} produces a $16\times 16$ skew-symmetric matrix $A_k$
realizing all subset densities on a sampled configuration at scale
$t=q^{-k\beta}$. For a subset $S\subseteq[8]$ of size $j$, the
coefficient of $z_S=\prod_{i\in S}z_i$ in $F_{A_k}(\mathbf 1,z)$ is
\[
 t^{\binom j2}\bigl(c_j+o(1)\bigr)
      \prod_{\substack{i<l\\i,l\in S}}|u_i-u_l|^\beta ,
\]
with $c_0=1$ for the empty set. Degrees three and four carry the powers
$t^3$ and $t^6$, respectively. Replacing each variable $z_i$ by
$t^{-3}z_i$ and multiplying the form by $t^6$ balances these two
degrees while driving all other degrees to zero: in
$t^6 F_{A_k}(\mathbf 1,t^{-3}z)$, a subset of size $j$ carries the
exponent
\[
 6+\binom j2-3j=\tfrac12(j-3)(j-4),
\]
which vanishes for $j\in\{3,4\}$ and is strictly positive otherwise.
Dividing by $c_4\ne 0$ and setting $\lambda=c_3/c_4$, we see that
$t^6 c_4^{-1} F_{A_k}(\mathbf 1,t^{-3}z)$ converges coefficientwise to
\begin{equation}\label{eq:weighted}
 \sum_{|S|=4}z_S\prod_{\substack{i<l\\i,l\in S}}|u_i-u_l|^\beta
 +\lambda\sum_{|S|=3}z_S\prod_{\substack{i<l\\i,l\in S}}|u_i-u_l|^\beta .
\end{equation}
For any fixed choice of projective values for the last two variables,
contraction is a continuous linear map on coefficient spaces, so the
preimage of $\mathcal D$ is closed. Passing to the limit inside this
closed preimage via \cref{cor:contract} (without needing to control
individual kernel entries or track singular points of the approximating
forms) shows that every specialization of the last two variables of
\eqref{eq:weighted} belongs to $\mathcal D$.

Now take $u_i=\pi^{(i-1)h}$ ($1\le i\le 8$) for an arbitrary positive
integer $h$. Whenever $i<l$, the ultrametric property gives
$|u_i-u_l|^\beta=r^{i-1}$ with $r=q^{-h\beta}$, so the coefficients of
\eqref{eq:weighted} are polynomials in $r$. Fixing the last two
variables to the specialization of \cref{lem:symmetric}, we find that
the preimage of $\mathcal D$ under this polynomial map from $\C$ to
coefficient space is Zariski closed and contains the infinitely many
points $r=q^{-h\beta}$ ($h\ge 1$). It must therefore be all of $\C$,
including $r=1$, a purely algebraic substitution that requires no
configuration of eight equidistant points in the local field. At $r=1$,
however, we obtain precisely the specialization of $e_4+\lambda e_3$
from \cref{lem:symmetric}, which lies outside $\mathcal D$ by
\cref{lem:closed}. This contradiction proves part~(2).
\end{proof}

\begin{corollary}[Separation on a product of balls]\label{cor:gap}
Fix a prime $p$ and an open ball $B\subseteq\Z_p$. There exist disjoint
subballs $B_1,\ldots,B_8\subseteq B$ and a constant $\epsilon>0$ such
that for all $4\le n\le\infty$, almost every $(x_i)\in\prod_{i=1}^8 B_i$,
and every complex $16\times 16$ skew-symmetric matrix $A$,
\[
 \max_{\varnothing\ne S\subseteq[8]}
 \left|\rho_{|S|}^{(n)}((x_i)_{i\in S})-\Pf A[S]\right|\ge\epsilon .
\]
In particular, no sequence of Pfaffian correlation arrays can converge
in measure on $B^j$ to these densities simultaneously for $1\le j\le 8$.
\end{corollary}
\begin{proof}
Set $\lambda=c_3/c_4$ using the leading constants from
\cref{prop:profile}, which are independent of $n\ge 4$, and fix the
last two coordinates as in \cref{lem:symmetric}. By the univariate
Zariski-closure argument above, some positive integer $h$ produces a
contracted form lying outside $\mathcal D$, hence at a strictly
positive distance $\delta>0$ from $\mathcal D$ in the maximum norm on
coefficients. Keeping this $h$ fixed, let the collision scale $k$ in
\cref{lem:sample} tend to infinity. By \cref{prop:profile}, since densities of orders above $n$ vanish and
all orders outside $\{3,4\}$ carry positive exponents of $t$, the
rescaled, contracted correlation forms converge to this fixed form uniformly over both the tuple and
$4\le n\le\infty$ (outside a null set).

Fix $k$ large enough that the distance from $\mathcal D$ remains at
least $\delta/2$, and take the corresponding subballs $B_1,\ldots,B_8$.
At this fixed scale, rescaling and contraction define a bounded linear
operator on coefficient vectors that maps every Pfaffian correlation
vector into $\mathcal D$. Dividing $\delta/2$ by its operator norm
yields the desired uniform separation $\epsilon>0$, since both the
correlation vector and every Pfaffian vector have empty-set coefficient
equal to $1$.

Finally, if a sequence of Pfaffian correlation arrays converged in
measure to $\rho_j^{(n)}$ on $B^j$ for every $1\le j\le 8$, passing to
a common almost everywhere convergent subsequence and applying Fubini's
theorem to the finitely many subsets on $\prod_{i=1}^8 B_i$ would
contradict the uniform lower bound.
\end{proof}

\section{Three correlations already rule out a common kernel}\label{sec:third}

When the point process has at most three particles, the eight-site
collision test can no longer produce a contradiction, because every
multi-affine polynomial of degree at most three on six sites is
automatically singular along the curve obtained by setting five
coordinates to infinity (where each monomial contains at least two
vanishing reciprocal coordinates in the local chart). Instead, we
exploit consistency across overlapping triples: holding two interior
sites fixed while varying a third site outside their ball yields
multiple linear equations for the same off-diagonal block, which we
then compare across different interior distances. This argument uses
only the first three correlation orders and applies directly to the
three-particle log gases in \cref{sec:end}.

\begin{theorem}[Obstruction through order three]\label{thm:third}
On a nonempty open ball in $\calO$, write $t_{xy}=|x-y|^\beta$ with
$\beta>0$. Suppose that the first three correlation densities satisfy
\begin{equation}\label{eq:thirddata}
 \rho_1=c,\qquad \rho_2(x,y)=c^2 f(t_{xy}),\qquad
 \rho_3(x,y,z)=c^3 w\,t_{xy}t_{xz}t_{yz},\qquad
 f(t)=u t-v t^\alpha ,
\end{equation}
almost everywhere, where $c>0$, $uvw\ne 0$, and $\alpha>2$. Then a
common complex block Pfaffian kernel exists through order two, whereas
no such kernel exists through order three.
\end{theorem}

In particular, the exact size-three densities \eqref{eq:exactthree}
have this form with $\alpha=4$ and $\beta=1$. The proof in
\cref{sec:shells} uses six exterior sites to impose six linear
constraints on the block joining two interior sites. The term
$-vt^\alpha$ allows us to interpolate quadratics first in the exterior
distances and then in the distance between the interior sites.

\subsection{The three-site identity}\label{sec:cyclic}
For $i\ne j$, write the $2\times 2$ block from site $i$ to site $j$ as
$X_{ij}J$. Because $JX^{\mathsf T}=(\operatorname{adj}X)J$ in
dimension two, skew-symmetry is equivalent to
$X_{ji}=\operatorname{adj}X_{ij}$. On two sites with diagonal blocks
$\alpha J$ and $\beta J$, the Pfaffian is $\alpha\beta-\det X_{ij}$.
On three sites with diagonal blocks $\alpha J,\beta J,\gamma J$ and
cyclic matrices $X=X_{12}$, $Y=X_{23}$, $Z=X_{31}$, the Pfaffian takes
the form
\begin{equation}\label{eq:cyclic}
 \alpha\beta\gamma-\alpha\det Y-\beta\det Z-\gamma\det X+
 \operatorname{tr}(XYZ).
\end{equation}
To verify \eqref{eq:cyclic} when $\alpha\ne 0$, eliminate the first
pair of indices by a unimodular congruence, leaving diagonal scalars
$\beta-\det X/\alpha$ and $\gamma-\det Z/\alpha$ together with the
off-diagonal block $(Y-\alpha^{-1}\operatorname{adj}(ZX))J$. Applying
the two-site formula and expanding
\[
 \det\bigl(Y-\alpha^{-1}\operatorname{adj}(ZX)\bigr)
 =\det Y-\alpha^{-1}\operatorname{tr}(YZX)
          +\alpha^{-2}\det Z\det X
\]
cancels the $\alpha^{-2}$ terms; multiplying by $\alpha$ and using
cyclicity of the trace yields \eqref{eq:cyclic}, which extends to
$\alpha=0$ by polynomiality.

\subsection{A constraint from six linear functionals}
Call six points in $\C^2$ \emph{unisolvent for quadratics} if every
polynomial of total degree at most two vanishing on all six points is
identically zero. Equip $M_2(\C)$ with the nondegenerate symmetric
bilinear form
\[
 [X,Y]=\operatorname{tr}(X\operatorname{adj}Y)
       =\det(X+Y)-\det X-\det Y,\qquad [X,X]=2\det X .
\]

\begin{lemma}\label{lem:thirdgram}
Let $(r_i,s_i)$, $1\le i\le 6$, be unisolvent for quadratics with
$s_i\ne 0$, and let $R_1,\ldots,R_6\in\mathrm{SL}_2(\C)$. Suppose that
for each of six points $(a,b)\in\C^2$ unisolvent for quadratics, there
exists a matrix $Y\in M_2(\C)$ (which may depend on $(a,b)$, while the
$R_i$ remain fixed) satisfying
\begin{equation}\label{eq:thirdsys}
 [Y,R_i]=2-r_i a+s_i b\quad(1\le i\le 6),\qquad \det Y=1-a .
\end{equation}
Then for all $1\le i,j\le 6$,
\begin{equation}\label{eq:thirdgram}
 [R_i,R_j]=2+s_i s_j
 \left(\frac{r_i-1}{s_i}-\frac{r_j-1}{s_j}\right)^2 .
\end{equation}
\end{lemma}

\begin{proof}
Write $r=(r_i)$, $s=(s_i)$, and $\mathbf 1=(1,\ldots,1)^{\mathsf T}$,
and define $T:M_2(\C)\to\C^6$ by $T(Y)=([Y,R_i])_{i=1}^6$. By
nondegeneracy of $[\cdot,\cdot]$, we have
$\rk T=\dim\operatorname{span}\{R_i\}$. We first show that $T$ is
injective.

The six vectors $(2,-a,b)$ span $\C^3$. Otherwise a nonzero
linear functional $(x_0,x_1,x_2)\mapsto \lambda_0 x_0+
\lambda_1 x_1+\lambda_2 x_2$ annihilating their span would give
a nonzero affine polynomial $2\lambda_0-\lambda_1 a+\lambda_2 b$
vanishing at all six test points. Thus the six right-hand sides
$2\mathbf 1-a r+b s$ of \eqref{eq:thirdsys} span the same space
as $\mathbf 1,r,s$. In particular, these three vectors lie in
$\operatorname{im}T$. They are independent by unisolvence of the
points $(r_i,s_i)$. If $\rk T=3$,
they would form a basis of $\operatorname{im}T$; writing the three
coordinate functionals of $T(Y)$ in this basis as $[Y,D_k]$
($0\le k\le 2$) gives
\[
 R_i=D_0+r_iD_1+s_iD_2,
\]
with $D_0,D_1,D_2$ linearly independent since the $R_i$ span a
three-dimensional space. The quadratic polynomial
$\det(D_0+xD_1+yD_2)-1$ then vanishes at all six points $(r_i,s_i)$,
hence identically. Comparing its nonconstant coefficients yields
$[D_j,D_k]=0$ for $j\in\{1,2\}$ and $k\in\{0,1,2\}$, placing the two
independent matrices $D_1,D_2$ inside the one-dimensional orthogonal
complement $\operatorname{span}(D_0,D_1,D_2)^\perp$, a contradiction.
Hence $\rk T=4$.

Let $U,V,W\in M_2(\C)$ be the unique preimages under $T$ of
$2\mathbf 1$, $-r$, and $s$, respectively, so that $Y=U+aV+bW$ at each
test point $(a,b)$. Then the quadratic polynomial
$\det(U+aV+bW)-(1-a)$ vanishes at all six test points and hence
identically, giving
\[
 [U,U]=2,\qquad [U,V]=-1,\qquad
 [V,V]=[U,W]=[V,W]=[W,W]=0 .
\]
Note that $W\ne 0$ because $T(W)=s\ne 0$. Completing the square with
respect to $[\cdot,\cdot]$, we set $H=V+U/2$ so that $H$ is orthogonal
to both $U$ and $W$ and satisfies $[H,H]=-1/2$. Because $W$ is
isotropic while $U$ and $H$ are not, both pairs $(U,W)$ and $(H,W)$ are
linearly independent; comparing dimensions yields
\[
 \operatorname{span}(U,W)^\perp=\operatorname{span}(H,W).
\]
On this two-dimensional subspace, the radical of the restricted pairing
is the line spanned by $W$, so every $L=\lambda H+\mu W$ satisfies
$[H,L]=-\lambda/2$ and $[L,L]=-\lambda^2/2=-2[H,L]^2$.

Now set $D_i'=(R_i-U)/s_i$. From the definitions of $U,V,W$ together
with $[R_i,R_i]=[U,R_i]=[U,U]=2$, we compute
\[
 [U,D_i']=0,\quad [W,D_i']=1,\quad
 [H,D_i']=(1-r_i)/s_i,\quad [D_i',D_i']=0 .
\]
Hence $L=D_i'-D_j'$ lies in $\operatorname{span}(U,W)^\perp$, and
substituting
\[
 [L,L]=-\frac{2([R_i,R_j]-2)}{s_i s_j},\qquad
 [H,L]=\frac{1-r_i}{s_i}-\frac{1-r_j}{s_j}
\]
into $[L,L]=-2[H,L]^2$ yields \eqref{eq:thirdgram}.
\end{proof}

\subsection{Two sets of distances}
Let $d$ range over any sufficiently small tail of the sequence
$q^{-k\beta}$ (discarding finitely many terms so that $1-f(d)\ne 0$).
We claim that each of the two sets parametrized by
\begin{equation}\label{eq:twosets}
 \left(\frac{1}{1-f(d)},\frac{w d^2}{1-f(d)}\right),
 \qquad (f(d),d)
\end{equation}
contains six points unisolvent for quadratics. For the first set,
homogenizing a quadratic and clearing denominators shows that the
projective coordinates $[1-f(d):1:wd^2]$ are an invertible linear
transform of $[1:f(d):d^2]$, so unisolvence reduces to the linear
independence of the six functions
\[
 1,\ d^2,\ d^4,\ f(d),\ d^2f(d),\ f(d)^2
\]
on the tail sequence. In any linear relation among them, the
highest power $d^{2\alpha}$ eliminates $f(d)^2$, after which the linear term $d$
eliminates $f(d)$; only then do we use $d^3$ to eliminate $d^2f(d)$,
so that the argument handles $\alpha=3$ without modification. For the
second set, we inspect $1,d,d^2,f(d),df(d),f(d)^2$, where the
successive largest powers $2\alpha,\alpha+1,\alpha$ eliminate the last
three functions in reverse order. These comparisons hold for every real
$\alpha>2$, because distinct real powers are linearly independent on
any positive sequence tending to zero (as seen by dividing by the
smallest power and iterating). In each case the evaluation vectors span
$\C^6$, and any six forming a basis are unisolvent for quadratics.

\subsection{Comparing distance shells}\label{sec:shells}
\begin{proof}[Proof of \cref{thm:third}]
Normalizing $\rho_j$ by $\rho_j/c^j$ scales any realizing kernel by
$c^{-1}$ (and conversely multiplying the kernel by $c$ restores the
original densities), so we may assume $c=1$. Through order two, any
symmetric pair density with $\rho_1=1$ can be realized by taking
diagonal blocks $J$ and off-diagonal blocks $X_{xy}J$ with
$X_{xy}=\diag(1-f(t_{xy}),1)$ in one direction of each pair and
$X_{yx}=\operatorname{adj}X_{xy}$ in the other, using a lexicographic
order on digit expansions to make a measurable choice of direction;
the two-site Pfaffian is then $1-\det X_{xy}=f(t_{xy})$.

Suppose now that a common block Pfaffian kernel represents the
correlations through order three on the observation ball. Fix a point
$o$ in this ball and choose six sufficiently small radii
$D_i=q^{-k_i\beta}$ so that the first family in \eqref{eq:twosets}
yields six points
\[
 h_i=1-f(D_i),\qquad (r_i,s_i)=(h_i^{-1},wD_i^2/h_i)
\]
unisolvent for quadratics. Pick sites $a_i$ in the shells
$t_{a_i o}=D_i$ and a countable dense subset $S$ of a smaller ball
$B_0$ centered at $o$ with $t_{xo}<\min_i D_i$ for all $x\in B_0$, so
that $t_{a_i x}=D_i$ throughout $B_0$. All kernel identities on
distinct sites through order three can be imposed simultaneously on
$\{a_1,\ldots,a_6\}\cup S$: sampling the six $a_i$ independently in
their shells and one point independently in each member of a countable
basis of subballs of $B_0$ (with respect to normalized Haar
restrictions) makes every finite marginal on distinct indices
absolutely continuous, so coincidences and exceptional sets for the
identities form a countable union of null sets.

Write the kernel blocks as $X_{xy}J$, fix square roots of the $h_i$,
and define
\[
 P_i(x)=X_{a_i x}/\sqrt{h_i}\in\mathrm{SL}_2(\C),\qquad
 P(x)=(P_i(x))_{i=1}^6\qquad (x\in S).
\]
For distinct $x,y\in S$, put $t=t_{xy}$ and $Y=X_{xy}$. Applying the
cyclic identity \eqref{eq:cyclic} to the triple $(a_i,x,y)$ gives
\[
 wD_i^2t=f(t)-2h_i+
           h_i\operatorname{tr}\bigl(P_i(x)Y P_i(y)^{-1}\bigr).
\]
Setting $R_i=P_i(x)^{-1}P_i(y)\in\mathrm{SL}_2(\C)$, cyclicity of the
trace rewrites this trace as $\operatorname{tr}(YR_i^{-1})=[Y,R_i]$,
so we obtain
\begin{equation}\label{eq:thirdpair}
 [Y,R_i]=2-r_i f(t)+s_i t,\qquad \det Y=1-f(t).
\end{equation}
For any single pair $(x,y)$, \eqref{eq:thirdpair} gives
\eqref{eq:thirdsys} at just one point $(a,b)=(f(t),t)$. Because moving
$y$ changes both $t$ and the matrices $R_i$, we cannot yet combine six
choices of $y$ directly to invoke \cref{lem:thirdgram}.

\smallskip
\noindent\emph{Keeping the six matrices fixed.}
For each nonempty subball $B\subseteq B_0$, take the Zariski closure
of $P(S\cap B)$ inside $\mathrm{SL}_2(\C)^6$. By Noetherianity, we may
choose a subball $B_*\subseteq B_0$ whose closure $Z$ is minimal; then
every nonempty subball of $B_*$ has the exact same closure $Z$. Fix a
point $x\in S\cap B_*$, and select six sufficiently small values $t$
from the second family in \eqref{eq:twosets} such that the pairs
$(f(t),t)$ are unisolvent for quadratics. For each such $t=q^{-k\beta}$,
the shell $t_{xy}=t$ contains the nonempty subball
$x+\pi^k+\pi^{k+1}\calO\subseteq B_*$ (for $k$ large enough), so the
values $P(y)$ from each of the six shells are Zariski dense in $Z$.

Although the six shells are disjoint, we can pass to a common
solvability locus inside $Z$. For each of the six values of $t$, let
$E_t\subseteq Z$ denote the set of tuples $P=(P_i)$ for which
\eqref{eq:thirdpair} admits a solution $Y\in M_2(\C)$ with
$R_i=P_i(x)^{-1}P_i$. With $P(x)$ fixed, these equations are polynomial
in $(P,Y)$, so $E_t$ is constructible by Chevalley's theorem
\cite{Chev} and dense in $Z$ by the shell argument just given. Even if
$Z$ is reducible, restricting to the complement of the remaining
components on each irreducible component shows that each $E_t$
contains a dense open subset of $Z$, and hence the intersection of the
six sets $E_t$ is also dense in $Z$.

Fix $P$ in this dense intersection. For each of the six distances
$t$ choose a solution $Y_t$ of \eqref{eq:thirdpair}. Although $Y_t$
may vary with $t$, all six systems use the \emph{same} matrices
$R_i=P_i(x)^{-1}P_i$. By
\cref{lem:thirdgram}, identity \eqref{eq:thirdgram} therefore holds on
a dense subset of $Z$, and since it is polynomial in $P$, it extends to
all of $Z$. Evaluating this polynomial identity at $P=P(x)\in Z$, without
assuming any correlation identity at coincident sites, yields $R_i=I_2$
and hence $[R_i,R_j]=2$ for all $i,j$. Because $s_i\ne 0$, the ratios
$(r_i-1)/s_i$ must be constant, forcing the six points $(r_i,s_i)$ to
be collinear and contradicting unisolvence.
\end{proof}

\subsection{Completing the classification}\label{sec:classification}
It remains to explain why $n=2$ behaves differently: one can encode an
arbitrary pair density in a single entry of each off-diagonal block
while choosing the remaining entries so that any three sites exhibit a
linear dependence among their rows.

\begin{proposition}\label{prop:two}
Let $\rho_2$ be any finite-valued measurable symmetric function off the
diagonal in $\calO^2$. Together with $\rho_1=c_1>0$ and $\rho_j=0$ for
$j>2$, it admits a block Pfaffian representation.
\end{proposition}
\begin{proof}
As before, dividing $\rho_j$ by $c_1^j$ normalizes $c_1=1$ (and
multiplying the constructed block kernel by $c_1$ restores the general
case). Fix a digit system for $\calO$ labeled by $\{0,\ldots,q-1\}$.
For $x\in\calO$ with digit sequence $(a_i)_{i\ge 0}$, define
$h(x)=\sum_{i\ge 0}a_i(2q)^{-i-1}$; this map is a measurable injection
because the first differing digit dominates the tail. Setting
$\Delta(x,y)=h(x)-h(y)$, define for $x\ne y$
\[
 L(x,y)=
 \begin{pmatrix}
 \Delta(x,y)&1\\ -1&-\rho_2(x,y)/\Delta(x,y)
 \end{pmatrix},
 \qquad L(x,x)=J .
\]
These blocks satisfy the skew-symmetry condition
$L(y,x)=-L(x,y)^{\mathsf T}$, and the two-site Pfaffian is
\[
 1-\Delta(x,y)\bigl(-\rho_2(x,y)/\Delta(x,y)\bigr)-1=\rho_2(x,y).
\]
On any $j$ sites, the $j$ rows corresponding to their first indices
consist of the successive pairs $(h(x_i)-h(x_l),1)$ as $l$ varies, and
therefore lie in a subspace of dimension at most two. Whenever
$j\ge 3$, these rows are linearly dependent and the $2j\times 2j$
Pfaffian vanishes identically.
\end{proof}

\begin{proof}[Proof of \cref{thm:main}]
By \cref{prop:profile,thm:general}, scalar kernels fail by order
four for $2\le n\le\infty$, and block Pfaffian kernels fail by
order eight for $4\le n\le\infty$. Here we include the zero
densities $\rho_j^{(n)}$ for $j>n$.
When $n=3$, applying \cref{thm:third} to \eqref{eq:exactthree} rules
out a block Pfaffian kernel (and hence, via the embedding in the
introduction, any scalar kernel) through order three. Through order two,
a scalar kernel is obtained by setting $K(x,x)=1$, $K(x,y)=1$, and
$K(y,x)=1-\rho_2^{(3)}(x,y)$ whenever $h(x)<h(y)$ in the digit order
above, and its block embedding supplies a block Pfaffian kernel.
Finally, \cref{prop:two} provides a block Pfaffian kernel for $n=2$,
while for $n=1$ the constant scalar kernel $K\equiv 1$ (whose sampled
matrices all have rank one) and its block embedding represent all
orders.
\end{proof}

\begin{remark}
The construction in \cref{prop:two} depends on the choice of digit
coordinates. It gives a pointwise correlation identity, with no
claim of translation invariance, boundedness, or trace-class
operator structure.
\end{remark}

\section{Five sites are optimal when \texorpdfstring{$n=3$}{n=3}}\label{sec:five}

We now allow the realizing skew-symmetric matrix to depend on the
finite sample. The lower and upper bounds in \cref{thm:five} draw on
different aspects of the data. On four sites it suffices that
the three normalized pair values at one site differ from one.
On five sites the nonzero triple Pfaffians and the vanishing full
Pfaffian leave ranks six and eight. We translate those
two rank possibilities into geometric conditions on a cubic polynomial
and eliminate them in \cref{sec:r6,sec:r8}, keeping the hypotheses for
the two bounds separate so that both apply to the three-particle log
gas in \cref{cor:gas}.

Throughout, we write $p_{ijk}$ for the value prescribed on $\{i,j,k\}$,
and similarly for other subsets.

\subsection{Why four sites always work}\label{sec:four}
We use one site to fix the traces of the three remaining edge matrices;
the remaining two Pfaffian equations then become linear in their
pairwise inner products and a single oriented volume term.

\begin{proposition}\label{prop:four}
At sites $0,1,2,3$, prescribe $p_i=1$ and pair values $q_{ij}=p_{ij}$
with $q_{0i}\ne 1$ for $i=1,2,3$. Then any four triple values and any
quadruple value admit a simultaneous complex block realization.
\end{proposition}
\begin{proof}
As in \cref{sec:cyclic}, take diagonal blocks $J$ and off-diagonal
blocks $X_{ij}J$ with $X_{ji}=\operatorname{adj}X_{ij}$. Set
$X_{0i}=t_i I_2$, where $t_i^2=1-q_{0i}\ne 0$, and denote the three
cyclic matrices on the edges $12,23,31$ by $X,Y,Z$; their determinants
must equal $1-q_{ij}$. We will apply \eqref{eq:cyclic} twice, before
and after eliminating site $0$.

Because $\operatorname{tr}(\operatorname{adj}X_{ij})=\operatorname{tr}X_{ij}$
and $t_it_j\ne 0$, each triple $0ij$ determines $\operatorname{tr}X_{ij}$
via
\[
 t_it_j\operatorname{tr}X_{ij}
 =p_{0ij}-1+t_i^2+t_j^2+\det X_{ij}.
\]
Decompose $X=xI_2+U$, $Y=yI_2+V$, and $Z=zI_2+W$ into scalar and
traceless parts. On the space of $2\times 2$ traceless matrices, the
bilinear form $\langle U,V\rangle=\operatorname{tr}(UV)/2$ is
nondegenerate, and the three self-pairings
$\langle U,U\rangle=x^2-\det X$, $\langle V,V\rangle$, and
$\langle W,W\rangle$ are already prescribed. Writing
\[
 d=\langle V,W\rangle,\quad e=\langle W,U\rangle,\quad
 f=\langle U,V\rangle,\qquad \tau=\operatorname{tr}(UVW)/2 ,
\]
we have $\operatorname{tr}(XYZ)/2=xyz+xd+ye+zf+\tau$. By
\eqref{eq:cyclic}, the triple $123$ prescribes this half-trace, which we
denote by $b$, so that $\tau=b-xyz-xd-ye-zf$.

To incorporate the quadruple value, eliminate site $0$: taking the
Schur complement adds $(t_iJ)^{\mathsf T}J^{-1}(t_jJ)=-t_it_jJ$ to
block $ij$, changing the diagonal blocks to $q_{0i}J$ and shifting the
scalar parts of the cyclic matrices to
\[
 x'=x-t_1t_2,\qquad y'=y-t_2t_3,\qquad z'=z-t_3t_1,
\]
while leaving their traceless parts $U,V,W$ unchanged. Their new
determinants, such as $\det(x'I_2+U)=(x')^2-\langle U,U\rangle$, are
therefore known. Since the eliminated pivot has Pfaffian $1$, the
prescribed quadruple value equals the three-site Pfaffian after
elimination, so \eqref{eq:cyclic} fixes a second half-trace
$b'=x'y'z'+x'd+y'e+z'f+\tau$ (even if some $q_{0i}$ vanishes).
Subtracting the two expressions eliminates $\tau$ and yields the linear
constraint
\[
 t_1t_2d+t_2t_3e+t_3t_1f=b-b'-xyz+x'y'z'.
\]

Let $M$ be the Gram matrix of $U,V,W$ with respect to
$\langle\cdot,\cdot\rangle$. Realizing $U,V,W$ with the prescribed
inner products and triple trace reduces to imposing $\tau^2=-\det M$.
Indeed, the identity $UV+VU=2\langle U,V\rangle I_2$ shows that $\tau$
is alternating in $(U,V,W)$, and evaluating on the orthogonal basis
$\diag(1,-1)$, $E_{12}+E_{21}$, $J$ (where $\tau=-1$ and
$M=\diag(1,1,-1)$) confirms $\tau^2=-\det M$. Conversely, over $\C$,
every symmetric $3\times 3$ matrix $M$ (singular or nonsingular) is
realized as a Gram matrix by congruence diagonalization; when $M$ is
nonsingular an isometry of determinant $-1$ adjusts the sign of $\tau$,
while when $M$ is singular the identity forces $\tau=0$.

Writing $m_1,m_2,m_3$ for the prescribed diagonal entries of $M$, we
expand
\[
 \det M=m_1m_2m_3-m_1d^2-m_2e^2-m_3f^2+2def.
\]
Eliminating $f$ via the linear constraint and substituting into
$\det M+\tau^2=0$, we observe that $\tau$ is affine in $(d,e)$, so the
sole cubic contribution comes from $2def$, whose homogeneous cubic part
is $-2de(t_1t_2d+t_2t_3e)/(t_3t_1)$. Setting $e=(t_1/t_3)d$ therefore
gives a univariate cubic in $d$ with nonzero leading coefficient
$-4t_1t_2/t_3^2$. Picking any complex root determines $e,f,\tau$,
after which realizing the resulting Gram matrix with the required sign
of $\tau$ and adding back the scalar parts $xI_2,yI_2,zI_2$ produces a
block realization satisfying all prescribed equations.
\end{proof}

For the size-three Haar densities \eqref{eq:exactthree}, the pair value
equals $1-p^{-3}$ at distance $1$ and is bounded above by
$(1+p^{-1})p^{-1}<1$ at all smaller distances. Thus \cref{prop:four}
establishes the four-site lower bound in \cref{thm:five}.

\subsection{The two possible ranks}
For a $10\times 10$ complex skew-symmetric matrix $A$ on five paired
sites with $p_S=\Pf A[S]$ and $p_\varnothing=1$, define the homogeneous
cubic polynomial
\begin{equation}\label{eq:cubic}
 C_A(y,z)=\sum_{|S|\le 3}p_S y^{3-|S|}z_S,
 \qquad z_S=\prod_{i\in S}z_i .
\end{equation}
Assume that all triple coefficients $p_{ijk}$ are nonzero while all
coefficients of orders four and five vanish, so that
$F_A(\mathbf 1,z)=C_A(1,z)$. We use the same letter $C$ without a
subscript for the cubic associated with prescribed correlation data.

Let $V=\C^{10}/\ker A$ carry the induced nondegenerate symplectic form
$\omega$, and let $E_i\subset V$ be the span of the two coordinate
vectors at site $i$. Because every triple Pfaffian is nonzero, any
three sites span a nondegenerate six-dimensional subspace of $V$; in
particular, each $E_i$ is two-dimensional and every three $E_i$ form a
direct sum. Since $\Pf A=0$, the rank of $A$ must be either six or
eight.

\begin{lemma}\label{lem:common}
If $\rk A=8$, then there exists a three-dimensional subspace
$W\subset V$ such that each intersection $E_i\cap W$ is a line and any
three of these five lines span $W$.
\end{lemma}
\begin{proof}
Let $\sigma:\bigoplus_{i=1}^5 E_i\to V$ be the addition map from the
external direct sum, with kernel $R=\ker\sigma$. Since the five site
planes span the eight-dimensional space $V$, we have $\dim R=2$, and no
nonzero element of $R$ can be supported on three or fewer sites because
every three site planes form a direct sum.

Let $\pi_i:R\to E_i$ be the $i$th coordinate projection. For each $i$,
the other four planes cannot span $V$: otherwise their eight basis
vectors would form a basis of the symplectic space $V$, forcing the
corresponding four-site Pfaffian to be nonzero. A linear dependence
among those eight vectors produces a nonzero element of $\ker\pi_i$, so
$\dim\pi_i(R)\le 1$. On the other hand, if $\pi_i(R)=0$, choosing
$j\ne i$ and any nonzero $r\in\ker\pi_j$ would leave $r$ supported on
at most three sites, a contradiction.

Thus each image $L_i=\pi_i(R)$ is a line in $E_i$. Set
$W=\sum_{i=1}^5 L_i\subseteq V$. Since $R\subseteq\bigoplus_{i=1}^5 L_i$,
restricting $\sigma$ to $\bigoplus_{i=1}^5 L_i$ leaves the kernel equal
to $R$, whence $\dim W=5-2=3$. Any three lines $L_i,L_j,L_k$ are
linearly independent (as $E_i+E_j+E_k$ is direct) and therefore span
$W$; intersecting $W=L_i+L_j+L_k$ with $E_i$ inside
$E_i\oplus E_j\oplus E_k$ yields $W\cap E_i=L_i$.
\end{proof}

In either rank, choose ordered bases $(a_i,b_i)$ of the site planes
$E_i$ such that each change of basis from the original coordinate pair
has determinant $1$ (which remains possible for any prescribed nonzero
vector $b_i\in E_i$ upon rescaling $a_i$), so that Pfaffian congruence
leaves every $p_S$ unchanged. Fixing a basis of $V$, let $X$ be the
matrix with columns $a_1,b_1,\ldots,a_5,b_5$, let $\Omega$ represent
$\omega$ on $V$, and set
\[
 A=X^{\mathsf T}\Omega X,\qquad
 Z=\diag(z_1 J,\ldots,z_5 J),\qquad
 D(z)=XZX^{\mathsf T}=\sum_{i=1}^5 z_i(a_i b_i^{\mathsf T}-b_i a_i^{\mathsf T}),
\]
where we continue to write $A$ for the Gram matrix in the new site
bases.

Our geometric analysis rests on the determinant identity
\begin{equation}\label{eq:detpencil}
 C_A(1,z)^2=\det(I-ZA)=\det(I-D(z)\Omega).
\end{equation}
For nonzero $z_i$, \eqref{eq:opp} and $J^{-1}=-J$ give
$F_A(\mathbf 1,z)=(\prod_i z_i)\Pf(A-Z^{-1})$; squaring and using
$\det(-Z)=\prod_i z_i^2$ yields the first equality (extended to all $z$
by polynomiality), while the second follows from
$\det(I-BC)=\det(I-CB)$ for rectangular matrices.

\begin{proposition}\label{prop:types}
If $\rk A=6$, then $C_A$ is a nonzero scalar multiple of the Pfaffian
of a $6\times 6$ skew-symmetric pencil whose coefficient of each $z_i$
has rank two. If $\rk A=8$ and the site bases are chosen with
$b_i\in E_i\cap W$, then for every nonzero $w\in W$ orthogonal to $W$,
the cubic $C_A$ vanishes identically on the projective plane cut out by
$yw=D(z)\Omega w$.
\end{proposition}
\begin{proof}
When $\dim V=6$, homogenizing \eqref{eq:detpencil} gives
\[
 C_A(y,z)^2=\det(yI-D(z)\Omega)
           =\det(\Omega)\det(y\Omega^{-1}-D(z)).
\]
Both factors on the right are determinants of skew-symmetric matrices,
so taking square roots shows that $C_A=\pm\Pf(\Omega)\Pf(y\Omega^{-1}-D(z))$.
The coefficient of $z_i$ in $y\Omega^{-1}-D(z)$ is
$b_i a_i^{\mathsf T}-a_i b_i^{\mathsf T}$, of rank two because
$a_i$ and $b_i$ are independent.

When $\dim V=8$, let $W\subset V$ be the three-dimensional subspace
from \cref{lem:common}. Because an alternating form on an
odd-dimensional space is degenerate, there exists a nonzero vector
$w\in W$ orthogonal to $W$. For this vector,
\[
 D(z)\Omega w=-\sum_{i=1}^5 z_i\,\omega(a_i,w)b_i\in W .
\]
At most two of the scalars $\omega(a_i,w)$ can vanish: otherwise $w$
would be orthogonal to three site planes while lying in their direct
sum (since their lines $\C b_i$ span $W$), contradicting nondegeneracy
of that six-dimensional sum (an argument that applies equally when
$\omega|_W=0$). Hence at least three coefficients $\omega(a_i,w)$ are
nonzero for independent vectors $b_i$, so the linear map
$z\mapsto D(z)\Omega w$ surjects onto $W$.

The vector equation $yw=D(z)\Omega w$ therefore defines a
three-dimensional subspace of $\C^6$ meeting the affine chart $y=1$,
whose projectivization is a plane in $\PP^5$. Whenever $y=1$ on this
plane, $w$ is a nonzero null vector of $I-D(z)\Omega$, so
\eqref{eq:detpencil} forces $C_A(1,z)=0$; by homogeneity and density of
the chart $y\ne 0$ in the plane, $C_A$ vanishes on the entire plane,
including along $y=0$.
\end{proof}

\subsection{A family of exact samples}
For the five-site obstruction, we treat a parametric family covering
both the size-three Haar eigenvalues and the three-particle log gas at
$\beta=1$. On five sites in a ball in $\calO$, prescribe
\begin{equation}\label{eq:powerdata}
 p_i=c,\qquad p_{ij}=u d_{ij}-v d_{ij}^4,\qquad
 p_{ijk}=w d_{ij}d_{ik}d_{jk},\qquad p_S=0\quad(|S|=4,5),
\end{equation}
with $cuvw\ne 0$, $p_\varnothing=1$, and $d_{ij}=|x_i-x_j|$. Choose
four strictly increasing, sufficiently large integers
$k_1<k_2<k_3<k_4$, and translate the five points
$\pi^{k_1},\pi^{k_2},\pi^{k_3},\pi^{k_4},0$ by the center of the ball,
thickening each into a subball of radius $q^{-(k_4+1)}$. On the product
of these five subballs, the pairwise distances are fixed at
\[
 d_{ij}=d_i=q^{-k_i}\quad(i<j),\qquad
 t=d_4,\quad r_i=d_i/t,\quad r_4=1,\quad \xi=t^{-1}.
\]
The resulting parameter tuples $(r_1,r_2,r_3,\xi)$ are Zariski dense in
the four-torus $(\C^\times)^4$: any polynomial vanishing on all such
$(d_1,d_2,d_3,d_4)$ vanishes identically (by varying $k_4$ first and
then $k_3,k_2,k_1$ in turn), and the change to $(r_1,r_2,r_3,\xi)$ is
an invertible Laurent-monomial transformation. Choosing $k_1$ large
enough also ensures that every pair value $p_{ij}$ is nonzero.

Let $C$ be the cubic \eqref{eq:cubic} of the data \eqref{eq:powerdata},
and consider the rescaled cubic $F(y,z)=C(-wy/(vt),z)/(wt^3)$. Writing
$D_i=r_i^4-(u/v)\xi^3 r_i$, we find
\begin{equation}\label{eq:fivefamily}
 F=-\frac{w^2}{v^3}\xi^6 y^3+\frac{cw}{v^2}\xi^5 y^2\sum_i z_i
     +y\sum_{i<j}D_i z_i z_j
     +\sum_{i<j<k} r_i^2r_j z_i z_j z_k .
\end{equation}
We now let $(r_1,r_2,r_3,\xi)$ vary freely in $(\C^\times)^4$,
keeping $r_4=1$ and $c,u,v,w$ fixed. In \eqref{eq:powerdata} we
set $d_{ij}=r_i/\xi$ for $i<j$, without requiring these values to be
distances. For $r\in\{6,8\}$ let $\mathcal R_r$ be the locus where
these data admit a block realization of rank $r$. After clearing
monomial denominators, the Pfaffian identities are polynomial equations. Rank $r$ requires that all
$(r+1)$-minors vanish and some $r$-minor be nonzero. Thus
$\mathcal R_r$ is constructible by projection \cite{Chev}. If $\mathcal R_r$ were Zariski
dense in $(\C^\times)^4$, it would contain a nonempty Zariski open
subset and hence be Euclidean dense in the torus. Given any sequence of
parameters in $(\C^\times)^4$ together with an invertible diagonal
rescaling of the variables at each step $m$, continuity at the $m$th
parameter then allows us to select a nearby point of $\mathcal R_r$
whose cubic, under the \emph{same} rescaling at step $m$, lies within
$1/m$ in coefficient norm. Consequently, every coefficientwise limit
obtained below would also be a limit of rescaled cubics coming from
$\mathcal R_r$; this approximation takes place entirely in coefficient
space and requires no convergence of the realizing matrices themselves.

Both specializations begin by replacing $z_1$ with $r_1^{-2}z_1$ in
\eqref{eq:fivefamily}, leaving $z_2,\ldots,z_5$ unchanged. This renders
all ten triple coefficients independent of $r_1$, while the
coefficients of $yz_1z_j$ and $y^2z_1$ become
\[
 r_1^2-\frac{u\xi^3}{vr_1},
 \qquad \frac{cw\xi^5}{v^2r_1^2}.
\]
Now set $\xi=\epsilon^2$ and let $\epsilon\to 0$, with the remaining
substitutions summarized in the table below (whose final column records
how the original site $1$ is labeled in the ensuing section).
\begin{center}
\begin{tabular}{cccccc}
\hline
Rank & $r_1$ & $r_2$ & $r_3$ & Substitute for $y$ & Label of site $1$\\
\hline
$6$ & $\epsilon^6$ & $1$ & $1$ & $\epsilon y$ & $5$ in \cref{sec:r6}\\
$8$ & $\kappa\epsilon^5$ & $1$ & $-1$ & $y$ & $1$ in \cref{sec:r8}\\
\hline
\end{tabular}
\end{center}
In the rank-six specialization, substituting $\epsilon y$ for $y$ sends
the coefficient of $yz_1z_j$ to $\epsilon(\epsilon^{12}-u/v)\to 0$ and
that of $y^2z_1$ to $cw/v^2$; before relabeling, the limiting cubic is
\begin{equation}\label{eq:lim6}
 e_3(z_1,\ldots,z_5)+\gamma y^2 z_1,\qquad \gamma=cw/v^2\ne 0.
\end{equation}
In the rank-eight specialization, taking any $\kappa\in\C^\times$ sends
the coefficient of $y^2z_1$ to $\gamma/\kappa^2$ (an arbitrary nonzero
complex number), kills all $yz_1z_j$ terms, drives all other pair
coefficients to $1$, and sends each triple coefficient to $-1$ when its
middle index is $3$ and to $1$ otherwise. Because these limits serve as
algebraic tests over $\C$, neither the negative value $r_3=-1$ nor the
divergent scale $1/\xi$ needs to arise from actual ultrametric
distances.

\section{Rank six and two collinear triples}\label{sec:r6}

We first rule out the rank-six limit \eqref{eq:lim6}. Its ten equal
triple coefficients allow us to normalize all five site frames into a
convergent configuration; the nonzero $y^2z_1$ coefficient keeps the matrix of the
$y$ term away from zero. The vanishing coefficients then force
four distinct points in an affine plane to be collinear, yielding
a common left eigenvector that the triple coefficients preclude.

By \cref{prop:types}, every rescaled rank-six cubic takes the form
\[
 K\Pf\left(yY+\sum_{i=1}^5 z_iP_i\right),\qquad
 P_i=\lambda_i U_i J U_i^{\mathsf T},
\]
where $Y$ is $6\times 6$ skew-symmetric, each $U_i$ is a $6\times 2$
frame, and any variable rescalings have been absorbed into
$K,Y,\lambda_i$. Throughout this section we relabel the distinguished
site of \eqref{eq:lim6} as site $5$, so our target limit is
$e_3(z)+\gamma y^2 z_5$ with $\gamma\ne 0$.

\begin{lemma}\label{lem:normal}
Suppose that all ten triple coefficients of a sequence of such cubics
converge to $1$. After passing to a subsequence, one can choose frames
leaving the cubics unchanged such that the first three $U_i$ are the
successive $6\times 2$ blocks of $I_6$, while the last two are the
vertical stacks $(I,I,I)$ and $(I,A,B)$ (with $I=I_2$). Moreover, all
weights $\lambda_i$ and $K$ converge to $1$, the matrices $A,B$
converge, and their limits share no common left eigenline.
\end{lemma}
\begin{proof}
By Pfaffian congruence, each triple coefficient $t_{ijk}$ equals
$K\lambda_i\lambda_j\lambda_k$ times the determinant of the
concatenated frame matrix $[U_i\ U_j\ U_k]$, so every three column
planes form a direct sum along the tail of the sequence. A global
change of coordinates sends the first three planes to the three
coordinate two-planes (multiplying $K$ by the inverse determinant).
The kernel of the projection of the fourth plane onto any one
coordinate plane is its intersection with the direct sum of the
other two. This intersection is zero, so all three projections
are invertible. A block-diagonal change of coordinates therefore
normalizes the fourth frame to $(I,I,I)$.
Likewise, the first projection of the fifth plane is invertible, so a
change of basis within that frame puts it in the form $(I,A,B)$. Each
of the first three frames may then be reset to its standard block,
absorbing the within-frame basis changes into the weights $\lambda_i$
via $SJS^{\mathsf T}=(\det S)J$. Dividing the pencil by $\lambda_4$ and
multiplying $K$ by $\lambda_4^3$ normalizes $\lambda_4=1$.

The five determinants for $123,124,134,234,235$ now all equal $1$,
which determines the remaining scalars explicitly:
\[
 (\lambda_1,\lambda_2,\lambda_3,\lambda_5)
 =\left(\frac{t_{123}}{t_{234}},\frac{t_{123}}{t_{134}},
 \frac{t_{123}}{t_{124}},\frac{t_{235}}{t_{234}}\right),
 \qquad K=\frac{t_{234}}{\lambda_2\lambda_3},
\]
all tending to $1$. The remaining five determinants, corresponding to
$135,125,345,245,145$, are $\det A$, $\det B$, $\det(A-I)$,
$\det(B-I)$, and $\det(B-A)$, each converging to $1$. Using
$\det(B-A)=\det A+\det B-\operatorname{tr}A\operatorname{tr}B+\operatorname{tr}(AB)$,
we obtain $\operatorname{tr}A,\operatorname{tr}B\to 1$ and
$\operatorname{tr}(AB)\to 0$. In particular, the eigenvalues of both
$A$ and $B$ converge to the roots of $x^2-x+1=0$. If $A$ and $B$ could
be simultaneously upper-triangularized along a subsequence,
$\operatorname{tr}(AB)$ would accumulate at $2$ or $-1$, a
contradiction. Thus $A$ and $B$ (and their transposes) eventually have
no common eigenline, nor do any of their limits.

Simultaneous conjugation now puts both matrices into a convergent form.
Specifically, for any $S\in\mathrm{GL}_2(\C)$, setting
$G=\diag(S,S,S)$ and replacing $U_i$ by $GU_iS^{-1}$ and $Y$ by
$(\det S)^{-1}GYG^{\mathsf T}$ applies a scaled congruence whose
Pfaffian multiplier is $(\det S)^{-3}\det G=1$, preserving the cubic
(even though the conjugating matrices $S$ themselves need not remain
bounded). Pick an eigenvector $v$ of $A$ with eigenvalue $a$;
eventually $Bv$ is linearly independent of $v$, and in the basis
$(v,Bv)$, the Cayley--Hamilton theorem for $B$ together with
$\operatorname{tr}(AB)$ yields
\[
 A=\begin{pmatrix}a&b\\0&d\end{pmatrix},\qquad
 B=\begin{pmatrix}0&-\det B\\1&\operatorname{tr}B\end{pmatrix},
 \qquad b=\operatorname{tr}(AB)-d\operatorname{tr}B .
\]
Ordering the eigenvalues $a,d$ so that they converge along a
subsequence ensures that both $A$ and $B$ converge.
\end{proof}

\begin{proposition}\label{prop:rigid}
With the relabeling above, $e_3(z)+\gamma y^2 z_5$ ($\gamma\ne 0$) is
not a coefficientwise limit of rank-six Pfaffian cubics.
\end{proposition}
\begin{proof}
Suppose such a sequence exists and normalize its frames via
\cref{lem:normal}. Although the site frames now converge, the skew
matrix $Y$ may still diverge. Write $a_5$ for the coefficient of
$y^2z_5$. It is quadratic in $Y$, with coefficients bounded along
the sequence, so $|a_5|\le C\|Y\|^2$ for a fixed $C>0$. Since
$a_5\to\gamma\ne0$, this bounds $\|Y\|$ away from zero.
Rescaling $y$ to
$y/\|Y\|$ and passing to a subsequence along which $Y/\|Y\|\to N$
produces a nonzero skew-symmetric matrix $N$ ($\|N\|=1$) for which the
coefficients of $y^3$, all $yz_iz_j$, and all $y^2z_i$ ($i\le 4$)
vanish in the limit, since each coefficient of $y^a$ is divided by
$\|Y\|^a$ whose reciprocal stays bounded. We use only these vanishing
coefficients together with $N\ne 0$, even though the coefficient of
$y^2z_5$ may now vanish. Write $A,B$ for the limiting matrices of
\cref{lem:normal}.

\smallskip
\noindent\emph{Four symmetric blocks.}
In the limiting pencil, the coefficient of $yz_1z_2$ is $\Pf(N_{33})$,
because the factors $z_1,z_2$ already exhaust the first four indices.
Hence $N_{33}=0$, and cyclic permutation gives $N_{11}=N_{22}=0$. Set
\[
 C_1=N_{23},\quad C_2=N_{31},\quad C_3=N_{12},\qquad
 C_4=-C_1-C_2-C_3.
\]
To read off the coefficient of $yz_1z_4$, delete the first pair of
indices and subtract the first surviving block from the second in both
rows and columns. This transforms the surviving part of $U_4$ into
$(I,0)$ and sends the reduced skew matrix to
\[
 \begin{pmatrix}0&C_1\\-C_1^{\mathsf T}&0\end{pmatrix}
 \ \longmapsto\
 \begin{pmatrix}0&C_1\\-C_1^{\mathsf T}&C_1^{\mathsf T}-C_1\end{pmatrix},
\]
whose lower-right Pfaffian is the coefficient of $yz_1z_4$. Its
vanishing forces $C_1=C_1^{\mathsf T}$, and cyclic symmetry gives
symmetry of $C_2,C_3$ (and hence $C_4$). The coefficient of $y^2z_i$
for $i=1,2,3$ then simplifies to $-\det C_i$, while for $i=4$
subtracting the first block from both others before deleting the first
pair sends $U_4$ to $(I,0,0)$, kills the two surviving diagonal blocks
by symmetry, and leaves the off-diagonal block
$N_{23}-N_{21}-N_{13}+N_{11}=C_1+C_3+C_2=-C_4$. Thus $\det C_i=0$ for
all $1\le i\le 4$.

\smallskip
\noindent\emph{A repeated direction.}
For a symmetric $2\times 2$ matrix $C$, write
$\nu(C)=(C_{11},C_{12},C_{22})^{\mathsf T}$. We claim that
\[
 \Pf N=\det\bigl(\nu(C_1),\nu(C_2),\nu(C_3)\bigr).
\]
Because the diagonal blocks of $N$ vanish, each perfect matching
that contributes a nonzero term pairs each block once with each of
the other two. Thus $\Pf N$ is trilinear in $(C_1,C_2,C_3)$. Swapping blocks
$1$ and $2$ is an even permutation of indices that replaces
$(C_1,C_2,C_3)$ by $(-C_2,-C_1,-C_3)$ by symmetry, and similarly for
the other swaps, making $\Pf N$ alternating. Evaluating on the ordered
basis $E_{11},E_{12}+E_{21},E_{22}$ gives the sole matching
$(16)(24)(35)$, which has sign $-1$ and entry product $-1$, fixing the
proportionality factor at $+1$.

Since $\Pf N=0$, the matrices $C_1,\ldots,C_4$ lie in a subspace of
dimension at most two. Because a projective line meets the smooth conic
$\det C=0$ of symmetric $2\times 2$ matrices in at most two points, the
nonzero matrices among $C_1,\ldots,C_4$ represent at most two
projective points on this conic. Since $N\ne 0$, at least one point
occurs, and if a point occurred only once its contribution to
$\sum_{i=1}^4 C_i=0$ could not be canceled by multiples of the other.
Therefore some rank-one symmetric direction occurs at least twice among
$C_1,\ldots,C_4$.

\smallskip
\noindent\emph{Two collinear triples.}
Pick a nonzero row vector $\ell\in\C^2$ annihilating the column space
of this repeated rank-one direction. The four points
\[
 m_1=\ell,\qquad m_2=\ell A,\qquad m_3=\ell B,\qquad m_4=0
\]
are pairwise distinct because every pairwise difference among
$I,A,B,0$ is invertible. We show that for each index $i$ carrying the
repeated direction, the vanishing of the $yz_i z_5$ coefficient forces
the other three points to be collinear. After removing $U_i$, the
reduced $4\times 4$ skew matrix has zero diagonal blocks and
off-diagonal block $\pm C_i=\alpha uu^{\mathsf T}$ (with $\alpha\ne 0$
and $\ell u=0$), representing a nonzero multiple of the wedge product
of $(u,0)$ and $(0,u)$. Up to a nonzero scalar, the mixed Pfaffian is
therefore the determinant formed by $(u,0)$, $(0,u)$, and the two
columns of the projected frame of $U_5$. Applying $\ell$ to each
two-dimensional summand realizes the quotient by the first two
vectors. For $i=4$ the same shear as above changes the two
surviving blocks of $U_5$ to $A-I$ and $B-I$. Thus the equation
for a selected index $i$ is the corresponding one below,
\[
 \det\begin{pmatrix}m_j\\m_k\end{pmatrix}=0
 \quad(i,j,k\text{ cyclic}),\qquad
 \det\begin{pmatrix}m_2-m_1\\m_3-m_1\end{pmatrix}=0
 \quad(i=4),
\]
where $(i,j,k)$ ranges over cyclic permutations of $(1,2,3)$
in the first formula. In either case the three points other than
$m_i$ are collinear. Because the repeated
direction occurs for at least two distinct indices $i$, we obtain two
collinear triples sharing two distinct points. They therefore define
the same affine line, which must pass through $m_4=0$. Hence $\ell A$
and $\ell B$ are both scalar multiples of $\ell$, making $\ell$ a
common left eigenvector of $A$ and $B$ and contradicting
\cref{lem:normal}.
\end{proof}

\section{Rank eight and secants of a conic}\label{sec:r8}
In rank eight, \cref{prop:types} yields a projective plane contained in
the cubic hypersurface. Exploiting the symmetry between the last two
sites converts this plane into a rank condition along one of fifteen
secants of a plane conic; an irreducibility argument then lets us rule
out all fifteen secants simultaneously by tracking a single moving
secant in a projective limit.

\subsection{A plane with injective projection}
Return to the original site numbering of \eqref{eq:fivefamily}. To
write $z_4$ and $z_5$ as linear functions on the projected plane, we
first ensure that the projection to $(y,z_1,z_2,z_3)$ is injective.
Write $e_i$ for the coordinate point on the $z_i$ axis, which is a
singular point of every cubic of the form \eqref{eq:cubic}.

\begin{lemma}\label{lem:inject}
Suppose the five-site data admit a rank-eight realization,
all triple Pfaffians are nonzero, and all four-site Pfaffians
vanish. Assume $p_4p_5\ne0$ and that the local Hessians of $C$
at $e_4$ and $e_5$ are nonsingular. Then $C$ vanishes on a projective plane whose
underlying three-dimensional vector space projects injectively
to the coordinates $(y,z_1,z_2,z_3)$. The same conclusion persists after any
invertible diagonal change of variables and nonzero scalar
multiplication.
\end{lemma}
\begin{proof}
Because diagonal rescalings and scalar multiplication fix the
coordinate points and preserve both Hessian nondegeneracy and
injectivity of the projection, it suffices to work directly with $C$.
Choose a nonzero vector $w_0$ in the radical of $\omega|_W$ as in
\cref{prop:types}, so that the vanishing subspace is defined by
\[
 y w_0+\sum_{i=1}^5 g_i z_i b_i=0,\qquad g_i=\omega(a_i,w_0).
\]
We claim that $g_4$ and $g_5$ are both nonzero. Suppose to the contrary
that $g_i=0$ for some $i\in\{4,5\}$, so that $w_0\in E_i^\perp$. Since
$p_i\ne 0$, the site plane $E_i$ is symplectic and we may project
orthogonally off $E_i$ onto $E_i^\perp$, denoting images by primes.
Because $W\cap E_i$ is a line, $W'$ is two-dimensional; moreover, the
projection fixes $w_0$ and preserves pairings with $w_0$, placing
$w_0\ne 0$ in the radical of $\omega|_{W'}$. Since an alternating form
on a two-dimensional space has rank $0$ or $2$, the subspace $W'$ must
be isotropic.

In the affine chart $z_i=1$, the quadratic part of $C$ at $e_i$ is
$\partial_{z_i}C$, as the terms independent of $z_i$ are cubic in the
remaining variables. In every Pfaffian containing site $i$, replacing
the other site vectors by their projections onto $E_i^\perp$ is a
unimodular shear, and the resulting orthogonal decomposition factors
out $p_i$. Writing $\ell_j(v)=\omega(a'_j,v)$ for $v\in W'$, we obtain
\[
 \partial_{z_i} C=p_i\det\left(y I_{W'}+
        \sum_{j\ne i} z_j b'_j \ell_j\right),
\]
because after elimination the singleton coefficients are $\ell_j(b'_j)$,
while for each pair $j,k$ the isotropy $\omega(b'_j,b'_k)=0$ makes the
four-row Pfaffian equal to
$\ell_j(b'_j)\ell_k(b'_k)-\ell_j(b'_k)\ell_k(b'_j)$, matching the
determinant expansion. The four matrix entries of the displayed
endomorphism on $W'$ are linear forms in five variables, so their
common kernel contains a nonzero vector; that vector lies in the
radical of the quadratic form $\partial_{z_i}C$, contradicting
nonsingularity of the Hessian at $e_i$. Thus $g_4,g_5\ne 0$, and since
$b_4,b_5$ are linearly independent by \cref{lem:common}, the linear
space projects injectively to $(y,z_1,z_2,z_3)$.
\end{proof}

\subsection{From a plane to a secant of a conic}\label{sec:graph}
The data in \eqref{eq:fivefamily} are unchanged when we exchange
sites $4$ and $5$. Consider, more generally, a homogeneous cubic
symmetric in $z_4,z_5$ of degree at most one in each. Write it as
\[
 F=G+(z_4+z_5)Q+z_4z_5 L,
 \qquad (\deg G,\deg Q,\deg L)=(3,2,1),
\]
where $G,Q,L$ are homogeneous polynomials in $(y,z_1,z_2,z_3)$. We work
on the open locus where $L\ne 0$, the quadratic $Q$ cuts out a smooth
conic on $\PP(\ker L)$, and $G$ intersects that conic in six simple
points. The first two conditions automatically guarantee the Hessian
hypotheses of \cref{lem:inject}: at $e_4$ and $e_5$, the tangent
quadrics are $Q+z_5L$ and $Q+z_4L$, and in coordinates with $Z=L$
writing $Q=Q_0+ZQ_1$ (with $Q_0$ independent of $Z$) and shifting $z_j$
to $z_j+Q_1$ splits off a hyperbolic plane from each quadric, leaving
the nondegenerate ternary form $Q_0$. We will apply \cref{lem:inject}
along approximating sequences before taking any limit, while $p_4$ and
$p_5$ remain nonzero.

Under \cref{lem:inject}, the vanishing plane is the graph of two linear
forms $(z_4,z_5)$ over a hyperplane $H\subset\C^4$ in the coordinates
$(y,z_1,z_2,z_3)$. Note that $H\ne\ker L$, as otherwise $G$ would
vanish identically on the conic $Q=0$ in $\PP(\ker L)$. Restricting $F$
to the two-dimensional subspace $E=H\cap\ker L$ gives
\begin{equation}\label{eq:line}
 G|_E+P Q|_E=0,\qquad P=(z_4+z_5)|_E ,
\end{equation}
where $P$ is uniquely determined because no line lies on the smooth
conic. Divisibility of $G|_E$ by $Q|_E$ means that the projective line
$\PP(E)$ meets the conic only at zeros of $G$. It cannot be tangent to
the conic, since $G$ would then vanish to order at least two along the
tangent direction, contradicting simplicity of the six intersections;
conversely, any line joining two of the six points yields such a
divisibility of binary forms. The candidate lines $\PP(E)$ are
therefore precisely the fifteen secants through pairs of the six
points.

Choose linear coordinates $(S,U,X,Z)$ with $Z=L$ in which a given
secant has the equation $X=hS+lU$ at $Z=0$. Every extension of $E$ and
$P$ to a hyperplane $H$ and a linear form $T=z_4+z_5$ on $H$ takes the
form
\[
 X=hS+lU+A Z,\qquad T=P(S,U)+B Z.
\]
Since $G+TQ=-z_4z_5Z$ on the graph, we obtain the identity
\begin{equation}\label{eq:square}
 D=\frac{T^2}{4}+\frac{G+TQ}{Z}=\frac{(z_4-z_5)^2}{4},
\end{equation}
where the numerator $G+TQ$ is divisible by $Z$ for every $A,B$ by
\eqref{eq:line}. Existence of the graph plane thus forces the ternary
quadratic form $D$ to have rank at most one.

\smallskip
\noindent\textit{Keeping track of unbounded slopes.}
To compactify the slope parameters $(A,B)$ when they diverge, evaluate
$G$ and $Q$ at $(S,U,hS+lU+AZ,J_0Z)$ and set, for $T=P+BZ$,
\begin{equation}\label{eq:compact}
 D^*=\frac{J_0 T^2}{4}+\frac{G+TQ}{Z}
 \qquad\text{for }[A:B:J_0]\in\PP^2 .
\end{equation}
At $J_0=1$ this recovers \eqref{eq:square}. Rescaling $(A,B,J_0)$ by
$r\ne 0$ replaces $Z$ by $rZ$ in the numerator $G+TQ$ while leaving the
denominator $Z$ unchanged, and the factor $J_0$ in the first term
ensures that $D^*$ transforms into $rD^*(S,U,rZ)$ with the same rank.
Explicitly, assigning weights $(w_S,w_U,w_Z)=(0,0,1)$, the $(i,j)$
entry of the symmetric matrix of $D^*$ is homogeneous of degree
$1+w_i+w_j$ in $(A,B,J_0)$, so every $2\times 2$ minor with row indices
$i,j$ and column indices $k,l$ is homogeneous of degree
$2+w_i+w_j+w_k+w_l$. The condition $\rk D^*\le 1$ therefore defines a
closed incidence inside the product of the secant chart with $\PP^2$
(including along $J_0=0$), whose image in the chart is closed by
projectivity \cite{Stacks}. Here $P$ varies regularly with the cubic
and secant by \eqref{eq:line}, since multiplication by the nonzero
binary quadratic $Q|_E$ is an injective linear map of constant rank
two.

\begin{lemma}[Passage to a limiting secant]\label{lem:secantlimit}
Let $F_m=G_m+(z_4+z_5)Q_m+z_4z_5L_m$ converge coefficientwise to
$F=G+(z_4+z_5)Q+z_4z_5L$, where each $F_m$ vanishes on a projective
plane projecting injectively to $(y,z_1,z_2,z_3)$. Assume that
$L\ne 0$, that $Q$ cuts out a smooth conic on $\PP(\ker L)$, and that
$G$ has six simple zeros on this conic. If the affine chart $X=hS+lU$
contains all fifteen limiting secants, then at least one of them admits
a point $[A:B:J_0]\in\PP^2$ for which $D^*$ in \eqref{eq:compact} has
rank at most one.
\end{lemma}
\begin{proof}
Holding $S,U,X$ fixed and using $L_m$ as the fourth linear coordinate
gives a valid coordinate system for all sufficiently large $m$, since
$S,U,X,L$ are linearly independent. Smoothness of the conic and
simplicity of the six intersections persist for large $m$, so by the
implicit function theorem we may label the six points locally to
converge to the six limiting points, ensuring that all fifteen secants
lie in the chart $X=hS+lU$. Each graph plane selects one secant via
\eqref{eq:line}; passing to a subsequence on which the selected pair of
labels is constant, both the secant and the linear form $P$ converge.
Because the projection of the incidence above is closed, the limiting
pair of cubic and secant lies in its image even when the affine slopes
$(A,B)$ diverge.
\end{proof}

\subsection{Irreducibility of the curve of secants}
Now take the rank-eight specialization of \eqref{eq:fivefamily} in the
original site order. To decouple the terms involving $y$ and $z_1$ and
put the conic into a clean normal form, introduce the coordinates
\[
 X=z_2,\quad U=z_3,\quad R=y+z_1,\quad S=y-z_1,\qquad
 \lambda=\frac{\gamma}{8\kappa^2}.
\]
Since the rescalings leave $z_4,z_5$ unchanged, the limit is
symmetric in these variables. Collecting the coefficients of $1$,
$z_4+z_5$, and $z_4z_5$ in \eqref{eq:fivefamily} gives
\begin{equation}\label{eq:family8}
 Z=L=R+X+U,\qquad Q=RX+SU-XU,\qquad
 G=RXU+\lambda (R+S)^2(R-S).
\end{equation}
On $Z=0$, the conic $SU-X^2-2XU=0$ is smooth, and in the chart $U=1$ it
is parametrized by $(R,S,X,U)=(-t-1,t^2+2t,t,1)$. Its six intersections
with $G=0$ form the fiber over $\lambda$ of the rational map
\begin{equation}\label{eq:cover}
 \phi(t)=\frac{-t(t+1)}{(t^2+t-1)^2(t^2+3t+1)} .
\end{equation}
At $U=0$, the sole conic point has $X=R=0$ and $G=-\lambda S^3\ne 0$.
The denominator is nonzero at both roots $0,-1$ of the numerator.
Thus $\phi$ is a separable map of degree six
whose general fiber consists of six distinct finite points. The next
lemma allows us to upgrade the existence of a single admissible pair in
each general fiber to a condition holding for every pair.

\begin{lemma}\label{lem:pairs}
The closure in $\PP^1\times\PP^1$ of
$\{(t,t'):\phi(t)=\phi(t'),\ t\ne t'\}$ is irreducible.
\end{lemma}
\begin{proof}
Homogenizing the coprime numerator and denominator of $\phi$ to degree
six and cross-multiplying cuts out a curve finite over the first
factor. A general fiber consists of six simple points, one of which
lies on the diagonal, and there are no vertical components because
$\phi$ is nonconstant. Hence the diagonal appears with multiplicity
one; dividing by its equation leaves a reduced residual curve of degree
five over $t$, every component of which meets the off-diagonal locus.

Over $t=0$, the diagonal point $(0,0)$ is absent because $\phi'(0)=-1$.
The remaining two points in the fiber are $(0,-1)$ and $(0,\infty)$,
both of which are smooth on the residual curve (since $t$ can be solved
locally as an analytic function of a coordinate at $t'$) with local
projection degrees $1$ and $4$, respectively, as $-1$ is a simple zero
and $\phi(1/\eta)=-\eta^4+O(\eta^5)$.

Every irreducible component surjects onto the first factor, and each
smooth point lies on a unique component. If the residual curve were
reducible, it would therefore split into two components, one passing
through $(0,-1)$ and the other through $(0,\infty)$. On the
normalization of the component through $(0,-1)$, the fiber over $t=0$
would consist of a single unramified point, forcing the projection to
have degree one and hence giving $t'=\sigma(t)$ for a rational map
$\sigma$ satisfying $\phi\circ\sigma=\phi$. Comparing degrees forces
$\sigma$ to be a M\"obius transformation preserving the zero divisor of
$\phi$: it must fix the unique quadruple zero $\infty$ and send $0$ to
$-1$, hence swap $0$ and $-1$. This determines $\sigma(t)=-1-t$, which
contradicts $\phi(-2)=2\ne -2/5=\phi(1)$.
\end{proof}

For a general value of $\lambda$, every off-diagonal pair $(t,t')$
defines a secant covered by the chart $X=hS+lU$ at $Z=0$; failure
requires $t^2+2t=(t')^2+2t'$, i.e.\ $t'=-2-t$, which occurs only
finitely often since $\phi(0)\ne\phi(-2)$. Discarding these exceptional
fibers together with the branch fibers and the fibers over $0$ and
$\infty$ leaves a nonempty irreducible open curve of ordered pairs on
which the secant varies regularly and the locus passing
\eqref{eq:compact} is closed.

\subsection{A rescaling of one secant}
\begin{proposition}\label{prop:rank8}
The parameter locus $\mathcal R_8$ admitting rank-eight realizations of
the data \eqref{eq:powerdata} is not Zariski dense in the four-torus.
\end{proposition}
\begin{proof}
\emph{From one pair to all pairs.}
Assume to the contrary that $\mathcal R_8$ is Zariski dense. For every
remaining value of $\lambda$, choose $\kappa\in\C^\times$ with
$\gamma/(8\kappa^2)=\lambda$. By the approximation argument of
\cref{sec:five}, there is a sequence of rescaled cubics from
$\mathcal R_8$ converging coefficientwise to the cubic \eqref{eq:family8}.
Each rescaled cubic is symmetric in $z_4,z_5$. The open conditions
of \cref{sec:graph} hold for all sufficiently late terms because
they hold at the limit. The original data have $p_4=p_5=c\ne0$,
and the diagonal rescalings are invertible at every finite step.
Thus \cref{lem:inject} provides an injectively projecting
plane for all sufficiently late terms, and \cref{lem:secantlimit}
implies that at least one secant over each such $\lambda$ passes the
rank test \eqref{eq:compact}. The closed set of pairs passing this test is therefore
infinite. By \cref{lem:pairs} our open curve is irreducible, and
every proper closed subset of an irreducible curve is finite.
It follows that \emph{every} pair on the open curve passes the
test. We may therefore choose a pair adapted to the limit below.

\smallskip
\noindent\emph{Following a secant.}
Set $t'=1/\eta$ and let $\eta\to 0$ avoiding the finitely many excluded
fibers, so that $\lambda=\phi(1/\eta)$ satisfies
$\lambda/\eta^4\to -1$. Since $\phi'(0)=-1$, the inverse function
theorem gives a unique $t$ near $0$ with $\phi(t)=\lambda$ and
$t=\eta^4+O(\eta^5)$. Because the endpoint $t'$ escapes to infinity in
the chart $U=1$, we rescale $S$ and $U$ reciprocally to preserve the
product $SU$ in the conic equation while separating the two endpoints
in the limit:
\[
 S=s/\eta,\qquad U=\eta u .
\]
In the coordinates $[s:u:X]$, the two endpoints are
$[\eta(t^2+2t):1/\eta:t]$ and $[1+2\eta:1:1]$, which converge to
$[0:1:0]$ and $[1:1:1]$, respectively. Their secant therefore has the
equation $X=\ell_\eta(s,u)$ with $\ell_\eta\to s$.

Writing $Q_\eta=Q$ and $G_\eta=G/\eta$, we rewrite \eqref{eq:family8}
as
\[
 Q_\eta=RX+su-\eta Xu,\qquad
 G_\eta=RXu+\frac{\lambda}{\eta^4}(\eta R+s)^2(\eta R-s).
\]
Along the secant at $Z=0$ we have $R=-X-\eta u$, so the restrictions of
$Q_\eta$ and $G_\eta$ converge to $s(u-s)$ and $-s^2(u-s)$,
respectively. By \eqref{eq:line}, the rescaled form
$P_\eta=P(s/\eta,\eta u)/\eta$ must therefore converge to $s$, since
multiplication by the nonzero limiting binary quadratic $s(u-s)$ is
injective and hence admits continuous division via a nonzero
$2\times 2$ minor.

\smallskip
\noindent\emph{Taking the projective limit.}
Denote by $B_{\rm old}$ the coefficient of $Z$ in $T$. Since
$P(s/\eta,\eta u)=\eta P_\eta$, we write $B_{\rm old}=\eta B$. For
each $\eta\ne 0$, the map
\[
 [A:B:J_0]\longmapsto [A:B_{\rm old}:J_0]=[A:\eta B:J_0]
\]
is an automorphism of $\PP^2$. Choose $[A:B:J_0]$ whose image passes
the rank test \eqref{eq:compact}, normalize the \emph{new}
representative $(A,B,J_0)$ to unit Euclidean norm (imposing no bound on
the original affine slopes), and pass to a convergent subsequence; we
suppress $\eta$ and keep the same letters for the limit. In
\eqref{eq:compact}, $T$ becomes $\eta(P_\eta+BZ)$, so the rescaled
quadratic form $D^*(s/\eta,\eta u,Z)/\eta$ has rank at most one and
equals
\[
 \frac{\eta J_0}{4}(P_\eta+BZ)^2+
 \frac{G_\eta+(P_\eta+BZ)Q_\eta}{Z},
 \qquad
 X=\ell_\eta+AZ,\quad R=J_0Z-X-\eta u .
\]
The unit-norm normalization keeps all parameters bounded, so the
first term vanishes as $\eta\to 0$. In the second term, the numerator
is divisible by the fixed variable $Z$ throughout, so division by $Z$
merely shifts coefficients and commutes with taking the limit, where
$\rk\le 1$ persists by the vanishing of $2\times 2$ minors. Setting
$\Lambda=(J_0-2A)s+A(J_0-A)Z$, we expand
\[
 RX=(-s+(J_0-A)Z)(s+AZ)=-s^2+Z\Lambda .
\]
Substituting into the limiting numerator $RXu+s^3+(s+BZ)(RX+su)$ and
canceling $Z$ leaves the ternary quadratic
\begin{equation}\label{eq:orders}
 (u+s+BZ)\Lambda+Bs(u-s).
\end{equation}
Over $\C$, a quadratic form of rank at most one is the square of a
linear form (possibly zero). Since \eqref{eq:orders} has no $u^2$ term,
that linear form must be independent of $u$, forcing the coefficient of
$u$ to vanish: $\Lambda=-Bs$. The quadratic \eqref{eq:orders} then
reduces to $-Bs(2s+BZ)$. Whenever $B\ne 0$, the linear factors $s$ and
$2s+BZ$ are independent, so this product can be a square only if
$B=0$, which forces $\Lambda=0$. Comparing the coefficients of $s$ and
$Z$ in $\Lambda$ gives $J_0=2A$ and $A^2=0$, hence $A=B=J_0=0$
(excluding the boundary $J_0=0$ as well) and contradicting the unit
norm.
\end{proof}

\begin{corollary}[Five-site obstruction]\label{cor:powerfive}
For the data \eqref{eq:powerdata} with $cuvw\ne 0$, every nonempty
open ball in $\calO$ contains five disjoint subballs such that no
choice of one site from each admits a block realization on all subsets.
\end{corollary}
\begin{proof}
If $\mathcal R_6$ were Zariski dense in $(\C^\times)^4$, the first
specialization of \cref{sec:five} (followed by the relabeling of
\cref{sec:r6}) would contradict \cref{prop:rigid}, while
\cref{prop:rank8} rules out Zariski density of $\mathcal R_8$. Since
the triple Pfaffians are nonzero and the five-site Pfaffian vanishes,
six and eight are the only possible ranks. By irreducibility of the
four-torus, $\overline{\mathcal R_6}\cup\overline{\mathcal R_8}$ is a
proper closed subset, so some genuine ultrametric distance tuple from
\cref{sec:five} lies in its complement. Every choice of one site from
each of the associated five subballs shares these exact pairwise
distances and hence the same unrealizable data.
\end{proof}

\begin{proof}[Proof of \cref{thm:five}]
Applying \cref{cor:powerfive} to \eqref{eq:exactthree} with $c=1$,
$u=1+p^{-1}$, $v=p^{-1}+p^{-3}$, and
$w=(1+p^{-1})(1+p^{-1}+p^{-2})$ yields the required five subballs,
while \cref{prop:four} establishes sharpness on four sites.
\end{proof}

\section{Applications to log gases and universality}\label{sec:end}

The collision law and the three-point test apply to log gases
also in positive characteristic. For matrices with non-Haar entries,
we use convergence of factorial moments to transfer the obstructions
for the limiting Haar densities.

\subsection{Canonical log gases}
Over $\Z_p$ the gas at $\beta=1$ describes the eigenvalues of a
Haar matrix conditioned on complete splitting \cite[Corollary 1.3]{SVP}.
For $N=3$ this raises the intensity from one to three. To apply
\cref{prop:four} we will compare the pair density with $3^2$.
For background see Sinclair \cite{Sinclair} and Webster \cite{Webster}.

\begin{corollary}\label{cor:gas}
Let $N\ge 1$ and $\beta>0$. Sample an $N$-tuple in $\calO^N$ with
density proportional to $V_N^\beta$ with respect to product additive
Haar probability, and forget the ordering of the particles. On every
nonempty open ball in $\calO$, the resulting point process admits a
common scalar kernel if and only if $N=1$ and a common block Pfaffian
kernel if and only if $N\le 2$, with the same sufficient obstructing
orders as in \cref{thm:main} (replacing $n$ by $N$). When $N=3$, both
types of kernel exist through order two and neither exists through
order three.

Moreover, when $N=3$ and $\beta=1$, take the pointwise versions in
\eqref{eq:gasthree} together with $\rho_j=0$ for $j\ge 4$, and test all
subsets. Then every four-site sample in $\calO$ admits a block
realization, whereas every nonempty open ball contains five disjoint
subballs such that no choice of one site from each admits a block
realization.
\end{corollary}
\begin{proof}
\emph{The collision law.}
Let $Z_N$ be the normalizing partition function; it is finite because
all ultrametric distances lie in $[0,1]$, and strictly positive because
almost every tuple has distinct entries. By translation invariance,
$\rho_1$ is constant with integral $N$, so $\rho_1=N$. For $1\le j\le N$,
selecting $j$ ordered particles in $N!/(N-j)!$ ways and integrating out
the remaining $N-j$ variables gives
\[
 \frac{\rho_j(\boldsymbol x)}{V_j(\boldsymbol x)^\beta}
 =\frac{N!}{(N-j)!\, Z_N}
 \int_{\calO^{N-j}} V_{N-j}(y)^\beta
       \prod_{a=1}^j\prod_{l=1}^{N-j}|x_a-y_l|^\beta\, d\mu^{N-j}(y),
\]
with $V_0=1$ and an empty integral equal to $1$. By uniform continuity
of the integrand on the compact space $\calO^{N}$, replacing every
$x_a$ by $x_1$ changes the right-hand side by $o(1)$ uniformly as
$D(\boldsymbol x)\to 0$. Translation invariance makes the resulting
value a constant, which is strictly positive since the diagonals have
measure zero; for $j>N$, $\rho_j=0$. \cref{thm:general} therefore gives
the scalar obstruction for $N=2$ and both obstructions for $N\ge 4$.
For $N=2$, \cref{prop:two} constructs a block Pfaffian kernel, while
for $N=1$ the single uniform particle is represented by $K\equiv 1$.

\smallskip
\noindent\emph{Three particles.}
When $N=3$, write $r=|x-y|$, $t=r^\beta$, and set
\[
 H=\int_{\calO}|z|^{2\beta}\,d\mu(z),\qquad
 I=\int_{\calO}|z|^\beta |z-1|^\beta\,d\mu(z).
\]
By translation invariance,
\[
 2(H-I)=\int_{\calO}(|z|^\beta-|z-1|^\beta)^2\,d\mu(z)>0,
\]
since the integrand is strictly positive on $\pi\calO$. To evaluate the
pair integral, translate $x$ to $0$, put $\delta=y-x$, and compare with
$H$. The integrands agree for $|z|>r$, whereas substituting
$z=\delta v$ on $|z|\le r$ brings out $r^{2\beta}$ from the two
distance factors and $r$ from the Haar measure, giving
\[
 \int_{\calO}|z|^\beta|z-\delta|^\beta\,d\mu(z)-H
       =r^{2\beta+1}(I-H).
\]
Multiplying by $t=r^\beta$ turns the correction term into
$(I-H)t^{3+1/\beta}$. At distinct points we therefore obtain
\begin{equation}\label{eq:gasthree}
 \rho_1=3,\qquad
 \rho_2=\frac{6}{Z_3}\bigl(Ht-(H-I)t^{3+1/\beta}\bigr),
 \qquad \rho_3=\frac{6}{Z_3} V_3^\beta .
\end{equation}
Dividing order $j$ by $3^j$ places these densities in the form
\eqref{eq:thirddata} with $\alpha=3+1/\beta>2$ and nonzero
coefficients, so \cref{thm:third} and the scalar embedding rule out
both types of kernel through order three. Existence through order two
follows from the scalar construction in the proof of \cref{thm:main}
applied to the normalized densities and rescaled by $3$.

\smallskip
\noindent\emph{The sharp sample size at $\beta=1$.}
When $\beta=1$, the exponent $3+1/\beta$ equals $4$, so the
unnormalized densities \eqref{eq:gasthree} take the form
\eqref{eq:powerdata} with nonzero constants
\[
 c=3,\qquad u=6H/Z_3,\qquad v=6(H-I)/Z_3,\qquad w=6/Z_3.
\]
\cref{cor:powerfive} immediately yields the five disjoint subballs.

For the four-site lower bound, we verify that $\rho_2(x,y)<9$ for all
distinct $x,y\in\calO$. Set $a=q^{-1}\le 1/2$ and
$g(r)=r(H-(H-I)r^3)$, so that $\rho_2(x,y)=6g(|x-y|)/Z_3$ and, upon
integrating out the third particle and translating the first to $0$,
$Z_3=\int_{\calO}g(|z|)\,d\mu(z)$. Summing over valuation shells yields
\[
 \int_{\calO}|z|^m\,d\mu(z)
 =(1-a)\sum_{k\ge 0}a^{(m+1)k}=\frac{1-a}{1-a^{m+1}}
 \qquad(m=1,2),
\]
so $H=(1-a)/(1-a^3)$. In the integral defining $I$, the residue classes
of $0$ and $1$ each contribute $a^2\int_{\calO}|z|\,d\mu(z)=a^2/(1+a)$,
while the remaining $q-2$ classes contribute $1-2a$ in total, yielding
$I=(1-a)/(1+a)$.

At distance $r=1$ we have $g(1)=I$, whereas every smaller distance
satisfies $r\le a$ and therefore $g(r)\le aH<I$, since
\[
 \frac{aH}{I}=\frac{a(1+a)}{1-a^3}\le\frac 67 .
\]
For the lower bound on $Z_3$, observe that
$g(r)-rI=(H-I)r(1-r^3)$ is strictly positive for $0<r<1$,
a range attained on a set of positive measure (even when $q=2$), so
\[
 Z_3>I\int_{\calO}|z|\,d\mu(z)
     =\frac{I}{1+a}\ge\frac{2I}{3}.
\]
Hence the normalized pair densities satisfy
\[
 \frac{\rho_2(x,y)}{3^2}
 =\frac{2g(|x-y|)}{3Z_3}\le\frac{2I}{3Z_3}<1
\]
for all $x\ne y$. Applying \cref{prop:four} to the normalized densities
$\rho_j/3^j$ on any four sites (with zero prescribed for the quadruple)
and multiplying the resulting skew-symmetric matrix by $3$ scales every
$2j\times 2j$ principal Pfaffian by $3^j$, restoring the original
correlation data and proving sharpness.
\end{proof}

\subsection{Universality for limiting factorial moments}
Entry laws may vary with the position and the matrix size.
To pass to factorial moments we use Shen's expectation
universality theorem \cite{Shen}, since weak convergence alone
does not suffice. See also \cite{Res} for the resultant method.

\begin{corollary}\label{cor:univ}
Let the entries of an $n\times n$ matrix be independent in $\Z_p$,
each giving mass at most $1-\alpha_n$ to any residue class modulo
$p$, where $0<\alpha_n\le 1-p^{-1}$. Count distinct roots of its
characteristic polynomial in $\Q_p$. Fix a nonempty open ball
$B\subseteq\Z_p$ and consider the limiting factorial moments of these
roots on products of pairwise disjoint clopen subsets of $B$. Require
the determinants or Pfaffians of a representing kernel to be locally
integrable off the diagonals. If $n\alpha_n\ge6\log n$ eventually, no
common scalar kernel represents these moments through order four on
$B$. If $n\alpha_n\ge10\log n$ eventually, the same holds for block
Pfaffian kernels through order eight.
\end{corollary}
\begin{proof}
Write $N_n(U)$ for the number of distinct roots in $U$. For
pairwise disjoint clopen sets $U_i$, the product of counts enumerates
ordered tuples of distinct roots. Taking all fields equal to $\Q_p$
in \cite[Theorem 1.3]{Shen} gives
\[
 \lim_{n\to\infty}\E\prod_{i=1}^j N_n(U_i)
 =\int_{U_1\times\cdots\times U_j}
       \rho_j^{(\infty)}(\boldsymbol x)\,d\mu^j(\boldsymbol x)
\]
when $n\alpha_n\ge(j+2)\log n$ eventually. The stated bounds
cover $j\le4$ and $j\le8$, respectively.

Suppose a common kernel represents these limits on $B$, and let $g_j$
be its order-$j$ determinant or Pfaffian. Any product of pairwise
disjoint clopen balls in $B$ is compact and avoids the diagonals.
Thus $g_j$ defines a finite complex measure there by local integrability.
It agrees with the measure of density $\rho_j^{(\infty)}$ on all
clopen subrectangles. These form a generating $\pi$-system, so the
densities agree almost everywhere on the product. Countably many such products cover the off-diagonal
locus in $B^j$. Since the diagonals are null, we obtain
$g_j=\rho_j^{(\infty)}$ almost everywhere for every tested order,
contradicting \cref{thm:main}.
\end{proof}

\end{document}